\documentclass[11pt,letterpaper]{amsart}
\usepackage{amsmath,amssymb,amsfonts}
\usepackage{mathtools}
\usepackage{bbm}
\usepackage{enumerate}
\usepackage{amscd, amssymb, latexsym, amsmath, amscd}
\usepackage[all]{xy}
\usepackage{pb-diagram}
\usepackage{mathrsfs}
\usepackage{pictexwd,dcpic}
\usepackage{hyperref,url}
\usepackage{color}

\usepackage{extarrows}

\usepackage{pb-diagram}
\theoremstyle{plain}

\newcounter{theorem}[section]
\numberwithin{theorem}{section}
\numberwithin{equation}{subsection}

\newtheorem{Thm}[theorem]{Theorem}

\newtheorem{Cor}[theorem]{Corollary}

\newtheorem{Lem}[theorem]{Lemma}

\theoremstyle{remark}
\newtheorem{Def}[theorem]{Definition}
\newtheorem{Rmk}[theorem]{Remark}

\newcommand{\Hom}{\operatorname{Hom}}

\newcommand{\GL}{\operatorname{GL}}

\newcommand{\SL}{\operatorname{SL}}

\newcommand{\Sp}{\operatorname{Sp}}

\newcommand{\Ind}{\operatorname{Ind}}

\newcommand{\Irr}{\operatorname{Irr}}

\newcommand{\scusp}{\operatorname{scusp}} 
 
\newcommand{\C}{\mathbb C}
\newcommand{\A}{\mathbb{A}}
\newcommand{\Q}{\mathbb{Q}}

\newcommand{\Z}{\mathbb{Z}}
\newcommand{\R}{\mathbb{R}}

\newcommand{\bm}{\begin{multline*}}
\newcommand{\tu}{\end  {multline*}}

\newcommand{\disc}{{\rm disc}}
\newcommand{\abs}{{\rm abs}}
\newcommand{\unit}{{\rm unit}}

\def\calA{\mathcal{A}}

\def\calC{\mathcal{C}}

\def\calH{\mathcal{H}}

\def\calR{\mathcal{R}}
\def\calS{\mathcal{S}}

\def\calV{\mathcal{V}}

\def\bfF{\mathbf{F}}
\def\bfG{\mathbf{G}}

\def\bfV{\mathbf{V}}
\def\bfW{\mathbf{W}}

\def\ra{\rightarrow}
\def\lra{\longrightarrow}

\title
{Unitary dual of classical groups via theta lifting: good parity case}
\author{Rui Chen and Jialiang Zou} 

\address{School of Mathematical Sciences, Zhejiang University, 866 Yuhangtang Road, Hangzhou 310058, China }
\email{rchenmat@zju.edu.cn}

\address{Academy of Mathematics and Systems Science, Chinese Academy of Sciences,
No. 55 Zhongguancun East Road, Beijing 100190, China }
\email{jlzou@amss.ac.cn}

\begin{document}

\begin{abstract}
Recently Atobe and M\'inguez showed that for $p$-adic split ${\rm SO}_{2n+1}$ and ${\rm Sp}_{2n}$, any irreducible unitary representation of good parity is of Arthur type. In this paper we use stable range theta lifting to extend their result to some other classical groups, including ${\rm Mp}_{2n}$, ${\rm SO}_{2n}$ (not necessarily quasi-split) and non-quasi-split ${\rm SO}_{2n+1}$. 
\end{abstract}

\maketitle

\textit{Keywords}: Unitary dual, Arthur type representations, Theta lifting\\

\textit{2020 Mathematics subject classification}: 22D10, 22E50, 11S37

\section{Main results}

Classifying irreducible unitary representations of classical groups over local fields is one of the most important problems in the representation theory of reductive groups. It dates back to Gelfand's work in the 1940s, and many mathematicians have contributed to this problem since then. Recently, Atobe and M\'inguez made a significant breakthrough \cite{atobe2025unitary}. Let $F$ be a non-Archimedean local field of characteristic zero. They proved the following beautiful and deep result.

\begin{Thm}\label{T:Atobe-Minguez-1}
Let $G$ be a symplectic group or split special odd orthogonal group over $F$, and $\pi$ an irreducible smooth representation of $G$. If $\pi$ is unitary, then its good parity part $\pi_{gp}$, defined in Definition \ref{D:GoodParityPart} below, is of Arthur type.    
\end{Thm}

\vskip 5pt

Here, the notion of ``\textit{Arthur type}'' means that $\pi$ belongs to a local A-packet of $G$. In this paper, all local A-parameters are assumed to have bounded image on the Weil group. Although not specifically noted in \cite[Thm. 3.1]{atobe2025unitary}, one can show that any local A-parameter whose associated A-packet contains $\pi_{gp}$ must be of good parity, see Section \ref{sub:metaplectic_and_even_orthogonal_case} for more details. The proof of the theorem uses very difficult techniques from the explicit construction of local A-packets of these groups \cite{MR4472864}. To extend this theorem to other groups, the primary obstacle is that the explicit construction of local A-packets is not available (though it is expected). For non-quasi-split groups, in many cases A-packets are not even defined yet!

\vskip 5pt

However, one can also consider this theorem from a global perspective. By the monumental work of Arthur \cite{MR3135650}, representations in local A-packets appear as local components of automorphic representations. Therefore one can make the following definition.

\begin{Def}\label{D:ArthurType}
Let $G$ be a classical group (symplectic, orthogonal, unitary and metaplectic groups) defined over $F$, and $\pi$ an irreducible smooth representation of $G$ of good parity. we say that $\pi$ is of \textit{discrete automorphic type}, if there exists a tuple of data $\left(\mathbf{F},\mathbf{G}, \Pi, v\right)$, where:
\begin{itemize}
    \item $\bfF$ is a number field, and $v$ is a finite place of $\bfF$;

    \vskip 5pt

    \item $\bfG$ is a classical group defined over $\bfF$ (of the same type as $G$), and $\Pi$ is an irreducible discrete automorphic representation of $\bfG$,
\end{itemize}
\vskip 5pt
such that the localizations of these data at $v$ give rise to $F$, $G$ and $\pi$, i.e.
\[
    \left(\bfF_v, \bfG_v, \Pi_v\right) \simeq \left(F, G, \pi\right).
\]
\end{Def} 

\vskip 5pt

Under this definition, whenever the notion of local A-packets is defined and \textit{Arthur's multiplicity formula} is available (for example, this is the case when $G$ is a symplectic group or quasi-split orthogonal groups \cite{MR3135650} \cite{MR3708200}; or when $G$ is a metaplectic group \cite{li2024arthur}), any irreducible smooth representation of discrete automorphic type must lie in a good parity local A-packet. Conversely, any irreducible smooth representation that lies in a good parity local A-packet must be of discrete automorphic type. To see this, one can first use the same argument as in \cite[Cor. 6.15]{ChenZouAMF2024} to globalize the local A-parameter, and then apply Arthur's multiplicity formula to globalize the representation. Readers may consult Lemma \ref{L:GlobalizationParameter} (and the paragraph after the proof of Lemma \ref{L:GlobalizationParameter}) below for an instance of this argument.
The main purpose of this paper is to extend the result of Atobe--M\'inguez to some other classical groups.

\begin{Thm}\label{T:Main-1}
Let $G$ be either 
\begin{itemize}
    \item a metaplectic group; or

    \vskip 5pt

    \item an even orthogonal group (not necessarily quasi-split); or

    \vskip 5pt

    \item a non-quasi-split odd orthogonal group, 
\end{itemize}
defined over $F$, and $\pi$ an irreducible smooth representation of $G$. If $\pi$ is unitary, then the good parity part $\pi_{gp}$ of $\pi$, defined in Definition \ref{D:GoodParityPart} below, is of discrete automorphic type in the sense of Definition \ref{D:ArthurType}.
\end{Thm}

\vskip 5pt

The main tool we shall use is the \textit{stable range theta lifting}. It enjoys many good properties, most notably the preservation of unitarity \cite{MR1001840}. Moreover, it has deep connections with the so-called ``\textit{low rank unitary representations}'', which have good local-global compatibility \cite{MR1448215}. Therefore, the stable range theta lifting is a perfect tool to prove our main theorem. The idea is as follows. We first consider the case that $G$ is a metaplectic group or an even orthogonal group defined over $F$. We pick a split odd orthogonal group or symplectic group $H$, depending on $G$, such that $G\times H$ is a reductive dual pair in the stable range and $G$ is the smaller member. Starting with an irreducible smooth unitary representation $\pi$ of $G$, one can consider the theta lift $\sigma$ of $\pi$ to $H$. It is easy to check that:
\begin{itemize}
    \item $\sigma$ is also unitary;

    \vskip 5pt

    \item $\sigma_{gp}$ is the theta lift of $\pi_{gp}$.
\end{itemize}
\vskip 5pt
By the work of Atobe--M\'inguez (Theorem \ref{T:Atobe-Minguez-1}), $\sigma_{gp}$ lies in a good parity local A-packet. Then we appeal to Arthur's multiplicity formula to globalize $\sigma_{gp}$ to a discrete automorphic representation $\Sigma$ over a number field. 
From the construction of $\Sigma$, we can conclude that $\Sigma$ is of low rank, i.e. it comes from an \textit{abstract theta lift} of an automorphic representation $\Pi$ of some small classical group (see Section \ref{sub:classical_groups_and_their_representations} for the definition of abstract theta lift). By the Howe duality and the conservation relation, one knows that $\Pi$ is a globalization of $\pi_{gp}$. Therefore, to show that $\pi_{gp}$ is of discrete automorphic type, it only remains to show that we can choose the globalization $\Sigma$ carefully so that $\Pi$ occurs in the discrete automorphic spectrum. We will achieve this by requiring that $\Sigma_w$ is ``\textit{negative}'' at an auxiliary finite place $w$ of the number field. When $G$ is a non-quasi-split odd orthogonal group, we can play the same game as above, but take $H$ to be a metaplectic group.

\vskip 5pt

Besides the good parity case, Atobe and M\'inguez also treated a slightly beyond case \cite[Thm. 4.1]{atobe2025unitary}, based on a previous result of Bo\v{s}njak--Stadler \cite[Thm. 1.2]{bovsnjak2025irreducibility}. We also extend these results to classical groups considered in Theorem \ref{T:Main-1} using the stable range theta lifting in Theorem \ref{T:Main-2_IrrParaInd} and Theorem \ref{T:Main-3UnitarityRamanujanBound}. 

\vskip 5pt

While preparing this paper, we learned from Baiying Liu and Chi-Heng Lo that they are also working on extending \cite[Thm. 3.1]{atobe2025unitary} to even orthogonal groups with Hazeltine \cite{hazeltine2026intersection}. They also use the stable range theta lifting as the main tool, but their method is purely local. Namely, they first develop the explicit construction of A-packets for even orthogonal groups, and then prove an analogue of \cite[Thm. 3.1]{atobe2025unitary} for even orthogonal groups.

\vskip 5pt

The paper is organized as follows. Section \ref{sec:preliminaries} contains the necessary background on theta correspondence. We recall the notion of low rank representations and study the behavior of the good parity part under theta correspondence, which will be used in the proof of Theorem \ref{T:Main-1}. In Section \ref{sec:proof_of_the_main_result}, we prove Theorem \ref{T:Main-1} using stable range theta lifting. Section \ref{S:ThmMain-2NProof} is devoted to the irreducibility of certain parabolic inductions, which will be used in the proof of  Theorem \ref{T:Main-3UnitarityRamanujanBound}.
 In Section \ref{sec:beyond_case}, we consider a case slightly beyond the range of the main theorem. Section \ref{sec:low_rank} contains some further remarks on low rank unitary representations.

\vskip 5pt

\subsection*{Notations and conventions} 

We end up this introduction by setting some general notations and conventions. 

\begin{itemize}
    \item Throughout this paper, $F$ will be a local field of characteristic $0$, Archimedean or not. The absolute value of $F$ will be denoted by $|\cdot|$. Although our main result only concerns about classical groups over $p$-adic fields, it would be convenient to include the Archimedean case in some discussions since we will use some global method.

    \vskip 5pt

    \item When $F$ is a non-Archimedean local field, we denote $WD_F=W_F\times\SL_2\left(\C\right)$ the Weil--Deligne group of $F$. An irreducible representation of $WD_F$ will be typically written as $\rho|\cdot|^xS_a$, where $\rho$ is an irreducible representation of $W_F$ with bounded image, $x\in\R$ and $S_a$ is the unique irreducible $a$-dimensional representation of $\SL_2\left(\C\right)$. 

    \vskip 5pt

    \item Suppose $G$ is a group defined over $F$. By ``representations'' of $G$, we mean ``smooth representations'' if $F$ is non-Archimedean, and ``smooth Fr\'echet representations of moderate growth'' if $F$ is Archimedean. Moreover, if $G$ is a metaplectic group, we further require that representations of $G$ to be ``genuine''. The set of all irreducible (genuine) representations of $G$ will be denoted by $\Irr\left(G\right)$.

    \vskip 5pt

    \item The general linear groups over $F$ will be denoted by $\GL_k\left(F\right)$, $k\in\Z_{>0}$. When $F$ is non-Archimedean, the set of all irreducible supercuspidal representations of $\GL_k\left(F\right)$ will be denoted by $\calC\left(\GL_k\left(F\right)\right)$, and the subset consisting of all irreducible unitary supercuspidal representations will be denoted by $\calC_{\unit}\left(\GL_k\left(F\right)\right)$. We put
    \[
    \calC\left(\GL\right) = \bigcup_{k\in\Z_{>0}}\calC\left(\GL_k\left(F\right)\right) \quad \textit{and} \quad \calC_{\unit}\left(\GL\right) = \bigcup_{k\in\Z_{>0}}\calC_{\unit}\left(\GL_k\left(F\right)\right).
    \]
    By the local Langlands correspondence (``LLC'' for short), each $\rho\in\calC\left(\GL\right)$ corresponds to an irreducible representation of $W_F$, and $\rho\in\calC_{\unit}\left(\GL\right)$ corresponds to an representation with bounded image. We shall use the same notation for $\rho\in\calC\left(\GL\right)$ and the corresponding representation of $W_F$.

    \vskip 5pt

    \item We shall use $\widetilde{\GL}_k\left(F\right)$ to denote the two fold cover of $\GL_k\left(F\right)$ as in \cite[Sect. 2.5]{MR3166215}. Using a non-trivial additive character $\psi_F$ one can define a genuine character $\chi_{\psi_F}$ of $\widetilde{\GL}_k\left(F\right)$ (see \cite[Sect. 2.6]{MR3166215}), and a bijection
    \[
        \tau \longmapsto \tau\chi_{\psi_F}
    \]
    between the set of equivalence classes of smooth representations of $\GL_k\left(F\right)$ and the set of equivalence classes of smooth genuine representations of $\widetilde{\GL}_k\left(F\right)$.

    \vskip 5pt

    \item Let $\tau$, $\tau_1$ and $\tau_2$ be smooth representations of general linear groups over $F$, and $\pi$ smooth representation of a classical group as in Section \ref{sub:classical_groups_and_their_representations} below. We shall use 
    \[
        \tau_1\times \tau_2 \quad \textit{and} \quad \tau\rtimes\pi
    \]
    to denote the normalized parabolic induction for general linear groups and classical groups. In the case of metaplectic groups, the symbol $\tau\rtimes \pi$ should be understood as the normalized parabolic induction $\Ind_P^G\left(\tau\chi_{\psi_F}\boxtimes \pi\right)$ as in \cite[Sect. 2.6]{MR3166215}. 

    \vskip 5pt

    \item We shall use black font letters to indicate global objects, and use capital Greek letters to denote representations of Adelic groups. For example, we shall use $\bfF$ to denote a number field, $\A_{\bfF}$ to represent the ring of Adele of $\bfF$, $\bfG$ to denote a group defined over some number field, and $\Pi$ to refer to a representation of some Adelic group. As usual, we use $\calA\left(\bfG\right)$ and $\calA^2\left(\bfG\right)$ to denote the space of automorphic forms and square integrable forms of the group $\bfG$.
\end{itemize}

\vskip 5pt

\subsection*{Acknowledgements} 
\label{ssub:acknowledgements}
The authors would like to thank Hiraku Atobe, Wee Teck Gan, and Alberto Mínguez for helpful discussions and their support during the preparation of this work. We also thank Baiying Liu and Chi-Heng Lo for helpful comments. Part of this work was done when the first author attended the conference ``The unitary dual of local reductive groups'' at the Instituto de Matemáticas Universidad de Sevilla (IMUS) in June 2026; he thanks the IMUS for the excellent conference and inspiring atmosphere. 

\vskip 10pt

\section{Preliminaries} 
\label{sec:preliminaries}

In this section, we fix some notations, review some basic facts about representations of classical groups, and recall the setup of the theta lifting.

\subsection{Classical groups and theta lifting} 
\label{sub:classical_groups_and_their_representations}

We fix $\epsilon\in\{\pm1\}$. Let $W$ be an $n$-dimensional $(-\epsilon)$-symmetric space over a local field $F$. Likewise, let $V$ be an $m$-dimensional $\epsilon$-symmetric space over $F$. We set:
\[
    \ell = n-m+\epsilon.
\] 
Let:
\[
    G\left(W\right) = \begin{cases}
        \textit{the metaplectic group }{\rm Mp}\left(W\right), \quad & \textit{if $\epsilon=+1$ and $m$ is odd};\\[5pt]
        \textit{the isometry group of }W, \quad & \textit{otherwise}.
    \end{cases}
\]
When $W=0$, we set $G\left(W\right)$ to be the trivial group. Let
\[
    \chi_W = \begin{cases}
        \textit{the trivial character of }F^\times, \quad & \textit{if $\epsilon=+1$};\\[5pt]
        \textit{the quadratic character associated to }W, \quad & \textit{if $\epsilon=-1$}.
    \end{cases}
\]
In the case when $\epsilon=-1$, denote by $\epsilon\left(W\right)$ the Hasse--Witt invariant of $W$. We define the group $H\left(V\right)$ and $\chi_V$ similarly by switching the roles of $W$ and $V$. These definitions also have their global counterpart. Namely, for spaces $\bfW$ and $\bfV$ over a number field $\bfF$, we can similarly define $G\left(\bfW\right)$ and $H\left(\bfV\right)$. But in the global setting $\chi_{\bfW}$ and $\chi_{\bfV}$ are automorphic characters.

\vskip 5pt

The two groups $G\left(W\right)$ and $H\left(V\right)$ defined above actually form a reductive dual pair.
To consider the local theta lifting for the reductive dual pair $G\left(W\right)\times H\left(V\right)$, one requires an additional datum, namely, a non-trivial additive character $\psi_F$ of $F$.
To elaborate, the tensor product $V\otimes W$ has a natural symplectic form, which induces a natural map
\begin{equation*}
G\left(W\right)\times H\left(V\right)\longrightarrow {\rm Mp}\left(W\otimes V\right).
\end{equation*}
Hence, we have a Weil representation $\omega=\omega_{V,W,\psi_F}$ of $G\left(W\right)\times H\left(V\right)$. Given an irreducible representation $\pi$ of $G\left(W\right)$, the maximal $\pi$-isotypic quotient of $\omega_{V,W,\psi_F}$ is of the form 
\begin{equation*}
\Theta_{V,W,\psi_F}\left(\pi\right)\boxtimes\pi
\end{equation*}
for some representation $\Theta_{V,W,\psi_F}\left(\pi\right)$ of $H\left(V\right)$ of finite length. By the Howe duality \cite{MR985172} \cite{MR1159105} \cite{MR3502978} \cite{MR3454380}, one knows that if $\Theta_{V,W,\psi_F}\left(\pi\right)$ is non-zero, then it has a unique maximal irreducible quotient $\theta_{V,W,\psi_F}\left(\pi\right)$.
Moreover, the map
\begin{align*}
    \theta_{V,W,\psi_F}: \left\{\pi\in\Irr\left(G\left(W\right)\right)\,\big|\,\Theta_{V,W,\psi_F}\left(\pi\right)\neq 0\right\} &\lra \Irr\left(H\left(V\right)\right)
\end{align*}
defined by sending each $\pi$ to $\theta_{V,W,\psi_F}\left(\pi\right)$ is injective. Globally, we can define a so-called ``\textit{abstract theta lifting}'', by doing the lifting place-wise. To be more precise, suppose that $G\left(\bfW\right)$ and $H\left(\bfV\right)$ form a reductive dual pair over a number field $\bfF$, and $\Pi = \otimes_v\,\Pi_v$ is an irreducible representation of the Adelic group $G\left(\bfW\right)\left(\A_\bfF\right)$. Given an additive character $\Psi_{\bfF}$, we define
\[
    \theta^{\abs}_{\mathbf{V},\mathbf{W},\Psi_{\bfF}}\left(\Pi\right) \coloneqq \mathop{\otimes}\limits_{v} \,\theta_{\mathbf{V}_v,\mathbf{W}_v,\Psi_{\bfF,v}}\left(\Pi_v\right).
\]
This is an irreducible representation of $H\left(\bfV\right)\left(\A_{\bfF}\right)$ if $\theta_{\mathbf{V}_v,\mathbf{W}_v,\Psi_{\bfF,v}}\left(\Pi_v\right)\neq 0$ for all places $v$. Note that this is \textit{not} the usual global theta lifting.

\vskip 5pt

\subsection{Unitary representations of low rank}
In this subsection we briefly review some results of low rank unitary representations. The notion of rank for unitary representations was first introduced by Howe \cite{MR777342} for symplectic groups and was extended to other classical groups by J-S. Li \cite{MR1008803}. Following \cite{MR1008803}, we say that an irreducible unitary representation of $H\left(V\right)$ is of low rank if its rank is less than $r_V$, where $r_V$ is the Witt index of the space $V$. Such representations can be described using theta lifting as follows.

\vskip 5pt

Assume that $r_V>\dim W$, so in particular the reductive dual pair $G\left(W\right)\times H\left(V\right)$ is in the stable range. For any irreducible representation $\pi$ of $G\left(W\right)$, it is well-known that its theta lift $\theta_{V,W,\psi_F}\left(\pi\right)$ to $H\left(V\right)$ is non-zero. Moreover, if $\pi$ is unitary, then by \cite{MR1001840}, so is $\theta_{V,W,\psi_F}\left(\pi\right)$. In \cite{MR1008803}, J-S. Li showed that this theta lift provides a bijection
\begin{equation*}
    \begin{array}{c}
        \displaystyle{\bigsqcup_{W'}}\Irr_{\unit}G\left(W'\right)\times\Big\{\textit{Characters of }H\left(V\right)\Big\}\\
        \Bigg\updownarrow\\
        \Big\{\textit{Irreducible unitary representations of }H\left(V\right)\textit{ of rank }\dim W\Big\}.
    \end{array}
\end{equation*}
where the disjoint union runs over all isometry classes of space $W'$ of the same dimension as $W$. The map sends a pair $\left(\pi,\chi\right)$ in the first set to a representation $\theta_{V,W',\psi_F}\left(\pi\right)\otimes\chi$ of $H$.

\vskip 5pt

This result has a global analog. Let $\bfF$ be a number field, $\A=\A_{\bfF}$ the ring of Adele, $\bfV$ a $\epsilon$-symmetric space over $\bfF$, and $\Sigma=\otimes_v\Sigma_v$ an irreducible unitary representation of $H\left(\bfV\right)\left(\A\right)$ that occurs as a subrepresentation of $\calA\left(H\left(\bfV\right)\right)$. One can still define the notion of rank for such a representation $\Sigma$. Let $n\in\Z_{>0}$ such that $n<r_{\bfV}$. Then by \cite[Lem. 3.2]{MR1001840}, the following are equivalent:
\begin{itemize}
    \item $\Sigma$ is of rank $n$;

    \vskip 5pt

    \item $\Sigma_v$ is of rank $n$ for all $v$;

    \vskip 5pt

    \item $\Sigma_v$ is of rank $n$ for some $v$.
\end{itemize}
\vskip 5pt
Suppose that $\Sigma$ satisfies the above equivalent conditions. Then, \cite[Prop. 5.7]{MR1448215} asserts that there exists a $\left(-\epsilon\right)$-symmetric space $\bfW$ over $\bfF$, together with an irreducible representation $\Pi=\otimes_v\Pi_v$ of $G\left(\bfW\right)\left(\A\right)$, and an automorphic character $\dot\chi$ of $H\left(\bfV\right)\left(\A\right)$, such that
\begin{equation*}
    \Sigma\simeq\theta^{\abs}_{\mathbf{V},\mathbf{W},\Psi_{\bfF}}\left(\Pi\right)\otimes\dot\chi.
\end{equation*}

\vskip 5pt

Finally, we recall an inequality of J-S. Li, which plays the crucial role in the proof of the main theorem. For any irreducible representation $\Pi$ of $G\left(\bfW\right)\left(\A\right)$, we define its multiplicities $m\left(\Pi\right)$ and $m_{\disc}\left(\Pi\right)$ by
\begin{align*}
    m\left(\Pi\right)&=\dim\Hom_{G\left(\bfW\right)\left(\A\right)}\big(\Pi,\calA\left(G\left(\bfW\right)\right)\big);\\
    m_{\disc}\left(\Pi\right)&=\dim\Hom_{G\left(\bfW\right)\left(\A\right)}\big(\Pi,\calA^2\left(G\left(\bfW\right)\right)\big).
\end{align*}
Obviously, $m_{\disc}\left(\Pi\right)\leq m\left(\Pi\right)$. Similarly, if $\Sigma$ is an irreducible representation of $H\left(\bfV\right)\left(\A\right)$, we have its multiplicities $m\left(\Sigma\right)$ and $m_{\disc}\left(\Sigma\right)$. By \cite[Thm. A]{MR1448215}, we have:

\begin{Thm}\label{T:J-S.LiInequality}
Assume that $r_{\bfV}>\dim\bfW$. Let $\Pi$ be an irreducible unitary representation of $G\left(\bfW\right)\left(\A\right)$ and $\theta^{\abs}_{\mathbf{V},\mathbf{W},\Psi_{\bfF}}\left(\Pi\right)$ its abstract theta lift to $H\left(\bfV\right)\left(\A\right)$. Then we have
\begin{equation*}
    m_{\disc}\left(\Pi\right)\leq m_{\disc}\left(\theta^{\abs}_{\mathbf{V},\mathbf{W},\Psi_{\bfF}}\left(\Pi\right)\right)\leq m\left(\theta^{\abs}_{\mathbf{V},\mathbf{W},\Psi_{\bfF}}\left(\Pi\right)\right)\leq m\left(\Pi\right).
\end{equation*}
\end{Thm}

\vskip 5pt

\subsection{Theta lifting and good parity part}\label{SS:Theta}

In this subsection we assume that $F$ is non-Archimedean. We will introduce the notion of ``\textit{good parity part}'', and show that the local theta lifting preserves good parity parts, at least under some mild assumptions. By the LLC for classical groups (see \cite{MR3135650, MR3708200, MR2999299, MR4308934, MR4776199}), there is a finite to one surjective map
\[
    LL: \bigsqcup_{W'}\,\Irr\left(G\left(W'\right)\right) \lra \Phi\left(G\left(W\right)\right),
\]
where $W'$ runs over all $n$-dimensional $(-\epsilon)$-symmetric spaces such that $G\left(W'\right)$ is a pure inner form of $G\left(W\right)$, and $\Phi\left(G\left(W\right)\right)$ is the set of L-parameters of $G\left(W\right)$. We recall that an element $\phi\in\Phi\left(G\left(W\right)\right)$ is an isomorphism class of self-dual representation of the Weil--Deligne group $WD_F$ of appropriate dimension and sign
\[
    \begin{cases}
        +1, \quad & \textit{if $G\left(W\right)$ is symplectic or even orthogonal};\\[5pt]
        -1, \quad & \textit{if $G\left(W\right)$ is metaplectic or odd orthogonal}.
    \end{cases}
\]
Therefore, we can decompose each L-parameter $\phi\in\Phi\left(G\left(W\right)\right)$ into ``\textit{good parity}'' part and ``\textit{bad parity}'' part. Let $\rho|\cdot|^xS_a$ be an irreducible summand of $\phi$. Following \cite[Sect. 2.4]{atobe2025unitary}, we say $\rho|\cdot|^xS_a$ is of good parity if $x\in\frac{1}{2}\Z$ and $\rho S_{a+2|x|}$ is self-dual of the same sign as $\phi$.
For convenience, we also recall that an A-parameter of $G\left(W\right)$ is an isomorphism class of self-dual representation of the group $WD_F\times\SL_2\left(\C\right)$ of appropriate dimension and sign (same as in the definition of L-parameters).

\begin{Def}\label{D:GoodParityPart}
Let $\pi$ be an irreducible representation of $G\left(W\right)$, and $\phi=LL\left(\pi\right)$ the L-parameter of $\pi$. We can decompose $\phi$ as 
\[
    \phi = \left(\phi_1|\cdot|^{x_1}+\cdots+\phi_r|\cdot|^{x_r}\right)+\phi_{gp} + \left(\phi_1|\cdot|^{x_1}+\cdots+\phi_r|\cdot|^{x_r}\right)^\vee,
\]    
where for each $i=1,2,\cdots,r$, $\phi_i$ is an irreducible representation of $WD_F$ with bounded image (so it corresponds to an irreducible unitary discrete series $\tau_i$ of some $\GL_{k_i}\left(F\right)$ under the LLC for general linear groups), $x_i\in\R$, such that $\phi_i|\cdot|^{x_i}$ is not of good parity, and
\[
    x_1 \leq \cdots \leq x_r\leq 0;
\]
$\phi_{gp}$ is the sum of all irreducible summands of $\phi$ of good parity.
Then, by properties of the LLC, there 
exists a unique irreducible representation $\pi_{gp}$ of the group $G\left(W_0\right)$, where $W_0$ is a space of appropriate dimension in the Witt tower containing $W$, with L-parameter $\phi_{gp}$, such that $\pi$ is the unique irreducible subrepresentation of 
\[
    \tau_1|\cdot|^{x_1}\times \cdots\times \tau_r|\cdot|^{x_r}\rtimes\pi_{gp}.
\]
This irreducible representation $\pi_{gp}$ of $G\left(W_0\right)$ is called the \textit{good parity part} of $\pi$. We say the representation $\pi$ is of good parity if $\pi=\pi_{gp}$.
\end{Def}

\vskip 5pt

This notion of ``good parity part'' can be described in terms of the \textit{supercuspidal support}. For an irreducible representation $\tau$ of a general linear group, there exists $\rho_1,\rho_2,\cdots,\rho_k\in\calC\left(\GL\right)$, such that $\pi$ is a subrepresentation of $\rho_1\times\cdots\times\rho_k$. The supercuspidal support of $\tau$ is defined to be the set 
\[
    \scusp\left(\tau\right) \coloneqq \left\{\rho_1,\cdots,\rho_k \right\}.
\]
For an irreducible representation $\pi$ of $G\left(W\right)$, there exists $\rho_1, \rho_2, \cdots, \rho_k \in \calC\left(\GL\right)$, and an irreducible supercuspidal representation $\pi_{sc}$ of a group $G\left(W_{sc}\right)$, where $W_{sc}$ is a space of appropriate dimension in the Witt tower containing $W$, such that there is an embedding
\[
    \pi\hookrightarrow \rho_1\times\rho_2\times\cdots\times\rho_k\rtimes\pi_{sc}.
\]
Same as \cite[Sect. 2.5]{MR4549708}, we set the supercuspidal support of $\pi$ to be the set
\[
    \scusp\left(\pi\right) \coloneqq \left\{\rho_1, \cdots, \rho_k, \rho_1^\vee, \cdots, \rho_k^\vee, \pi_{sc}\right\}.
\]
In both cases, the supercuspidal support is uniquely determined by $\tau$ and $\pi$ respectively. We say a supercuspidal representation $\rho\in\scusp\left(\pi\right)\backslash\left\{\pi_{sc}\right\}$ is of good parity with respect to $G\left(W\right)$, if there exists $\rho_0\in\calC_{\unit}\left(\GL\right)$ and $x\in\frac{1}{2}\Z$, such that $\rho \simeq \rho_0|\cdot|^x$, and $\rho_0S_{1+2|x|}$ is self-dual of the same sign as the L-parameter $\phi=LL\left(\pi\right)$.

\begin{Lem}\label{L:GoodParityNScusp}
In the context of the above, let $\pi$ be an irreducible representation of $G\left(W\right)$. Suppose that $W_0$ is a space in the Witt tower containing $W$, and $\pi_0$ is an irreducible representation of $G\left(W_0\right)$. Then the following statements are equivalent:
\begin{enumerate}
    \item $\pi_0\simeq \pi_{gp}$ is the good parity part of $\pi$;

    \vskip 5pt

    \item $\pi_0$ satisfies the following properties:
    \vskip 5pt
\begin{itemize}
    \item there is an irreducible representation $\tau$ of a general linear group, such that there is an embedding
\[
    \pi \hookrightarrow \tau\rtimes\pi_{0},
\]
    and any $\rho\in\scusp\left(\tau\right)$ is not of good parity.

    \vskip 5pt

    \item any $\rho\in\scusp\left(\pi_0\right)\backslash\left\{\pi_{sc}\right\}$ is of good parity.
\end{itemize}
\end{enumerate}
\end{Lem}

\vskip 5pt

\begin{proof}
For symplectic groups and split special odd orthogonal groups, this is a consequence of Jantzen's decomposition \cite[Thm. 9.3]{MR1481814}, see also \cite[Sect. 2.5]{MR4549708}. For other classical groups, the arguments in \cite{MR1481814} still work with mild modifications.

\end{proof}

\vskip 5pt

Likewise, by switching the roles of $W$ and $V$, the same discussion is also applicable to $H\left(V\right)$. Therefore, for an irreducible representation $\sigma$ of $H\left(V\right)$, we can also define its good parity part $\sigma_{gp}$. The following lemma shows that the theta lifting preserves the good parity parts.


\begin{Lem}\label{L:GoodParityNTheta}
Let $\pi$ be an irreducible representation of $G\left(W\right)$, and suppose that its good parity part $\pi_{gp}$ is an irreducible representation of $G\left(W_0\right)$, where $W_0$ is a space in the Witt tower containing $W$. If the theta lift $\sigma=\theta_{V,W,\psi_F}\left(\pi\right)$ is non-zero and $\Theta_{V_0,W_0,\psi_F}\left(\pi_{gp}\right)$ is irreducible, then 
\[
    \sigma_{gp} = \theta_{V_0,W_0,\psi_F}\left(\pi_{gp}\right),
\]  
where $V_0$ is a space in the Witt tower containing $V$, and $\dim V -\dim V_0 = \dim W -\dim W_0$. 
\end{Lem}

\vskip 5pt

\begin{proof}
Recall that by Lemma \ref{L:GoodParityNScusp}, there exists an irreducible representation $\tau$ of a general linear group, such that there is an embedding
\[
    \pi \hookrightarrow \tau\rtimes\pi_{gp},
\]
and any $\rho\in\scusp\left(\tau\right)$ is not of good parity with respect to $G\left(W\right)$. Similar to the computation in the proof of \cite[Prop. 5.2]{MR3714507}, we obtain that
\[
    \theta_{V,W,\psi_F}\left(\pi\right) \hookrightarrow \tau\chi_V^{-1}\chi_W\rtimes\Theta_{V_0,W_0,\psi_F}\left(\pi_{gp}\right),
\]
where $V_0$ is a space as stated in the lemma. Easy to check that any $\rho'\in\scusp\left(\tau\chi_V^{-1}\chi_W\right)$ is still not of good parity with respect to $H\left(V\right)$. Therefore to prove this lemma, it only remains to check that $\sigma_0 = \theta_{V_0,W_0,\psi_F}\left(\pi_{gp}\right)$ is of good parity. To check this, we appeal to Kudla's result. By \cite[Thm. 2.5]{MR818351}, for any $\rho'\in\scusp\left(\sigma_0\right)\backslash\left\{\sigma_{0,sc}\right\}$, it is either 
\begin{itemize}
    \item of the form $\rho'\simeq \rho\chi_V^{-1}\chi_W$ for some $\rho\in\scusp\left(\pi_{gp}\right)$; or 

    \vskip 5pt

    \item of the form $\chi_W|\cdot|^x$ for some $x\in\frac{1-\ell}{2}+\Z$. 
\end{itemize}
\vskip 5pt
In any case, $\rho'$ is of good parity with respect to $H\left(V\right)$. Therefore $\sigma_0$ is of good parity, and it follows that $\sigma_{gp} = \sigma_0$ as desired.

\end{proof}

\vskip 10pt


\section{Proof of the main result} 
\label{sec:proof_of_the_main_result}

Now we are ready to prove the main result (Theorem \ref{T:Main-1}) of this paper. So in this section, $F$ will be a non-Archimedean local field of characteristic zero. Let $G$ be one of the groups considered in Theorem \ref{T:Main-1}, and $\pi$ an irreducible unitary representation of $G$. Our goal is to globaliza $\pi$ to an irreducible discrete automorphic representation. We can pick a pair of spaces $W$ and $V$ as in Section \ref{sub:classical_groups_and_their_representations}, such that:

\begin{itemize}
    \item the group $G$ is isomorphic to the group $G\left(W\right)$ defined in Section \ref{sub:classical_groups_and_their_representations};

    \vskip 5pt

    \item the space $V$ is maximally split, and the dimension of $V$ is ``\textit{large enough}''.
\end{itemize}
\vskip 5pt
To be more precise, ``{large enough}'' means the following two requirements: 
\begin{enumerate}
    \item the Witt index $r_V$ satisfies $r_V>\dim W$;

    \vskip 5pt

    \item for any $\rho\in\scusp\left(\pi\right)\backslash\left\{\pi_{sc}\right\}$, if we write $\rho\simeq\rho_0|\cdot|^x$ for some $\rho_0\in\calC_{\unit}\left(\GL\right)$ and $x\in\R$, then $\frac{1-\ell}{2}>|x|$.
\end{enumerate}
\vskip 5pt
In particular, the dual pair $G\left(W\right)\times H\left(V\right)$ is in the stable range. Here we recall that $\ell = \dim W -\dim V+\epsilon$ is negative. We fix a non-trivial additive character $\psi_F$, and consider the theta lifting from $G\left(W\right)$ to $H\left(V\right)$. 

\vskip 5pt

\subsection{Metaplectic and even orthogonal case} 
\label{sub:metaplectic_and_even_orthogonal_case}

It would be convenient to first consider the case that $G=G\left(W\right)$ is a metaplectic group or an even orthogonal group. So by our convention, $H\left(V\right)$ is either a split odd orthogonal group or a symplectic group, and Arthur's multiplicity formula is available \cite{MR3135650}. Let $\sigma = \theta_{V,W,\psi_F}\left(\pi\right)$. Since $\pi$ is unitary, it follows from \cite{MR1001840} that $\sigma$ is also unitary. The result of Atobe--M\'inguez (Theorem \ref{T:Atobe-Minguez-1}) then asserts that its good parity part $\sigma_{gp}$ is of Arthur type, i.e. lies in a local A-packet of $H\left(V_{gp}\right)$, where $V_{gp}$ is a space in the Witt tower containing $V$.
For the purpose of applying the global method, we claim that any local A-parameter $\psi$ of $H\left(V_{gp}\right)$ such that $\sigma_{gp}\in\Pi_{\psi}\left(H\left(V_{gp}\right)\right)$ must be of good parity. Indeed, suppose on the contrary that $\psi$ is not of good parity, then it admits a decomposition
\[
    \psi = \rho_0S_a\boxtimes S_b + \psi_0 + \rho_0^\vee S_a\boxtimes S_b,
\]
where $\rho_0$ is an irreducible representation of the Weil group $W_F$ with bounded image, and $a,b\in\Z_{>0}$, such that $\rho_0S_a\boxtimes S_b$ is not self-dual of the same parity as $\psi$.
By the construction of A-packets \cite[Thm. 2.5]{MR4472864}, $\sigma_{gp}$ must be of the form
\[
   \sigma_{gp}\simeq \tau\rtimes\sigma_0,
\]
where $\tau = u_{\rho_0}\left(a,b\right)$ is the Speh representation corresponding to the A-parameter $\rho_0S_a\boxtimes S_b$ as defined in \cite[Eq. 2.1]{bovsnjak2025irreducibility} (same as $\Sp(\rho_0,a,b)$ defined in \cite[Sect. 2.3]{atobe2025unitary}), and $\sigma_0$ is an irreducible representation of a smaller classical group. Since elements in $\scusp\left(\tau\right)$ are of the form $\rho_0|\cdot|^x$ for some $x\in\frac{a+b}{2}+\Z$, they are not of good parity with respect to $H\left(V_{gp}\right)$. This contradicts the fact that $\sigma_{gp}$ is of good parity.

\vskip 5pt

The challenge we need to face is to show that the unitary representation $\sigma_{gp}$ is of low rank, and the rank is exactly $\dim W_{gp}$. Note that a priori we do not know whether $\pi_{gp}$ is unitary, so we can not conclude this directly from \cite{MR1008803}. We will circumvent the difficulty by globalizing $\sigma_{gp}$ in a particular way. The following observation is key.

\begin{Lem}\label{L:LargeSL2Type}
Let $\psi$ be a good parity local A-parameter of $H\left(V_{gp}\right)$, such that $\sigma_{gp}\in\Pi_{\psi}\left(H\left(V_{gp}\right)\right)$. Then $\psi$ contains the Jordan block $\chi_W\boxtimes S_{-\ell}$, i.e. $\chi_W\boxtimes S_{-\ell}\subset\psi$.
\end{Lem}

\vskip 5pt

\begin{proof}
By Lemma \ref{L:GoodParityNTheta}, we have 
\[
    \sigma_{gp} = \theta_{V_{gp}, W_{gp}, \psi_F}\left(\pi_{gp}\right),
\]
where $W_{gp}$ is a space in the Witt tower containing $W$ satisfying the dimension condition $\dim W-\dim W_{gp}=\dim V -\dim V_{gp}$, and the good parity part $\pi_{gp}$ is a representation of $G\left(W_{gp}\right)$. Since the dual pair $G\left(W\right)\times H\left(V\right)$ is in the stable range, so is $G\left(W_{gp}\right)\times H\left(V_{gp}\right)$. It then follows from \cite[Prop. 3.2]{MR3502978} that $\sigma_{gp}$ has non-zero $\chi_W|\cdot|^{\frac{1+\ell}{2}}$-derivative. By \cite[Prop. 2.6]{MR4472864}, there exists a Jordan block
\[
    \chi_WS_a\boxtimes S_b\subset\psi,
\]
with the property that $\frac{a-b}{2}=\frac{1+\ell}{2}$. The condition $r_V>\dim W$ forces that we must have $a=1$ and $b=-\ell$.   

\end{proof}

\vskip 5pt

We thus set $\psi^\flat = \left(\psi-\chi_W\boxtimes S_{-\ell}\right)\chi_W^{-1}\chi_V$. This is a local A-parameter of $G\left(W_{gp}\right)$, hence also an A-parameter of pure inner forms of $G\left(W_{gp}\right)$. It was predicted by Adams' conjecture \cite[Sect. 4.5, Conj. B]{MR1021501} that irreducible representations in $\Pi_{\psi}\left(H\left(V_{gp}\right)\right)$ all come from the theta lifts of representations of pure inner forms of $G\left(W_{gp}\right)$ with A-parameter $\psi^\flat$. We shall globalize this local A-parameter $\psi^\flat$ first. 

\begin{Lem}\label{L:GlobalizationParameter}
In the context of the above, there exists a tuple of data $\left(\bfF, \bfW^*, \Psi^\flat, v_1, v_2, w_1, w_2\right)$, where: 

\begin{itemize}
    \item $\bfF$ is a number field, and $v_1, v_2,w_1, w_2$ are four finite places of $\bfF$;

    \vskip 5pt

    \item $\bfW^*$ is a $\left(-\epsilon\right)$-symmetric space defined over $\bfF$, such that $G\left(\bfW^*\right)$ is quasi-split, and $\Psi^\flat$ is an elliptic A-parameter of $G\left(\bfW^*\right)$,
\end{itemize}
\vskip 5pt
satisfies the following properties:
\begin{enumerate}
    \item at the places $v_1$ and $v_2$, we have $\left(\bfF_{v_1}, \Psi^\flat_{v_1}\right)\simeq\left(\bfF_{v_2}, \Psi^\flat_{v_2}\right)\simeq \left(F, \psi^\flat\right)$ and $\bfW^*_{v_1}\simeq \bfW^*_{v_2}$; moreover, $G\left(\bfW^*_{v_1}\right)\simeq G\left(\bfW^*_{v_2}\right)$ is a pure inner form of $G\left(W_{gp}\right)$, and if $G\left(W_{gp}\right)$ is quasi-split, we may further require that $\bfW^*_{v_1}\simeq \bfW^*_{v_2}\simeq W_{gp}$;

    \vskip 5pt

    \item the localization maps $\iota_{v_1}:\calS_{\Psi^\flat}\ra\calS_{\Psi^\flat_{v_1}}$ and $\iota_{v_2}:\calS_{\Psi^\flat}\ra\calS_{\Psi^\flat_{v_2}}$ agree;

    \vskip 5pt

    \item at the place $w_1$ the localization $\Psi^\flat_{w_1}$ is discrete and co-tempered; 

    \vskip 5pt

    \item at the place $w_2$ the the localization map of component groups $\iota_{w_2}:\calS_{\Psi^\flat}\ra\calS_{\Psi^\flat_{w_2}}$ is an isomorphism. 
\end{enumerate}

\end{Lem}

\vskip 5pt

Here, the terminology ``\textit{co-tempered}'' means that the restriction of $\Psi^\flat_{w_1}$ to the Deligne $\SL_2\left(\C\right)$ is trivial (see \cite[Sect. 1.10]{AGIKMS2024LIR}); and we follow the notations in \cite[Sect. 1.4]{MR3135650} for component groups associated to global and local A-parameters.

\vskip 5pt

\begin{proof}[Proof of Lemma \ref{L:GlobalizationParameter}]
This lemma can be proved in the same way as in \cite[Cor. 6.15]{ChenZouAMF2024}. For the sake of the completeness, we sketch the proof here.

\vskip 5pt

Firstly we choose a number field $\bfF$, together with four places $v_1$, $v_2$, $w_1$ and $w_2$ of $\bfF$, such that $\bfF_{v_1}\simeq \bfF_{v_2}\simeq F$, and $\bfF_{w_1}\simeq \bfF_{w_2}$ are finite extensions of $\Q_2$ with sufficiently big residue fields. Such a field $\bfF$ exists by \cite[Cor. E.2]{ChenZouAMF2024}, and the condition on $\bfF_{w_1}\simeq \bfF_{w_2}$ guarantees that there are enough irreducible self-dual representations of $W_{\bfF_{w_1}}\simeq W_{\bfF_{w_2}}$, see \cite[App. B]{ChenZouAMF2024} for more details.

\vskip 5pt

Secondly we globalize the local A-parameter $\psi^\flat$. As explicated at the beginning of this subsection, $\psi$ must be of good parity, not to mention $\psi^\flat$. Therefore we can write
\[
    \psi^\flat=\sum_i\phi_i\boxtimes S_{d_i}
\]
for some (not necessarily distinct) $n_i$-dimensional irreducible self-dual representations of the group $WD_F\times SL_2\left(\C\right)$. For each index $i$, we pick up an irreducible self-dual representations $\rho_{w,i}$ of $W_{\bfF_{w_1}}\simeq W_{\bfF_{w_2}}$, with the same dimension and parity of $\phi_i$. Since there are enough irreducible self-dual representations of $W_{\bfF_{w_1}}\simeq W_{\bfF_{w_2}}$, we can further require that $\rho_{w,i}\not\simeq\rho_{w,j}$ whenever $i\neq j$. Applying \cite[Lem. 6.13, Lem. 6.14]{ChenZouAMF2024}, we can globalize each $\phi_i$ to an irreducible self-dual cuspidal representation $\Phi_i$ of $\GL_{n_i}(\A_{\bfF})$ with the same parity as $\phi_i$, such that $\Phi_{i,v_1}\simeq\Phi_{i,v_2}\simeq\phi_{i}$ and $\Phi_{i,w_1} \simeq\Phi_{i,w_2}\simeq \rho_{w,i}$. Let 
\[
    \Psi^\flat = \sum_i \Phi_i \boxtimes S_{d_i}
\]
be a formal finite sum. In the case that $G\left(W_{gp}\right)$ is a metaplectic group, by our construction $\Psi^\flat$ is of symplectic type. We set $\bfW^*$ to be a symplectic space defined over $\bfF$ of dimension $\dim W_{gp}$. 
In the case that $G\left(W_{gp}\right)$ is an even orthogonal group, by our construction $\Psi^\flat$ is of orthogonal type. At each place $u$ of $\bfF$ we can pick up a quadratic space $W^*_u$ of dimension $\dim W_{gp}$, discriminant $\det\left(\Psi^\flat_u\right)$ and Hasse--Witt invariant
\[
\begin{cases}
    \epsilon\left(W_{gp}\right) \quad & \textit{if $u\in\{v_1,v_2\}$ and $G\left(W_{gp}\right)$ quasi-split};\\[5pt]
    +1 \quad & \textit{otherwise},
\end{cases}
\]
so $\Psi^\flat_u$ is a local A-parameter of $G\left(W^*_u\right)$. Then by the local-global principle for quadratic spaces, there exists a quadratic space $\bfW^*$ defined over $\bfF$, such that we have $\bfW^*_u\simeq W^*_u$ for all place $u$. It is easy to check that in any case $G\left(\bfW^*\right)$ is quasi-split, and $\Psi^\flat$ is an elliptic A-parameter of $G\left(\bfW^*\right)$.

\vskip 5pt

Finally, by the construction the localization maps $\iota_{v_1}:\calS_{\Psi^\flat}\ra\calS_{\Psi^\flat_{v_1}}$ and $\iota_{v_2}:\calS_{\Psi^\flat}\ra\calS_{\Psi^\flat_{v_2}}$ agree. Also, the localizations $\Psi^\flat_{w_1}\simeq \Psi^\flat_{w_2}$ are
\[
    \sum_i\rho_{w,i}\boxtimes S_{d_i},
\]
hence they are discrete and co-tempered. The localization map $\iota_{w_2}:\calS_{\Psi^\flat}\ra\calS_{\Psi^\flat_{w_2}}$ takes the basis element corresponding to $\Phi_i\boxtimes S_{d_i}$ to the basis element corresponding to $\rho_{w,i}\boxtimes S_{d_i}$, which is both injective and surjective, hence an isomorphism. 

\end{proof}

\vskip 5pt

We shall divide the globalization of $\sigma_{gp}$ into three steps. Some auxiliary discrete automorphic rperesentations will be constructed first.

\vskip 5pt

$\diamond$ \textit{Step 1:} Note that $G\left(\bfW^*\right)$ is either a globally quasi-split even orthogonal group, or a metaplectic group. Thanks to the work of Arthur \cite{MR3135650} and Li \cite{li2024arthur}, at each place $u$ of $\bfF$, the local A-packet $\Pi_{\Psi^\flat_u}\left(G\left(\bfW^*_u\right)\right)$ is defined; it is equipped with a map
\[
    J_u:\Pi_{\Psi^\flat_u}\left(G\left(\bfW^*_u\right)\right) \lra \Irr\left(\calS_{\Psi^\flat_u}\right).
\]
By \cite[Prop. 7.4.1]{MR3135650} \cite[Prop. 6.3.4]{li2024arthur} $\Pi_{\Psi^\flat_u}\left(G\left(\bfW^*_u\right)\right)$ is non-empty.
We shall appeal to Arthur's multiplicity formula to construct a discrete automorphic representation from the data $\left(\bfF, \bfW^*, \Psi^\flat, v_1, v_2, w_1, w_2\right)$. We define an irreducible representation $\Pi^\flat = \otimes_u \Pi^\flat_u$ of $G\left(\bfW^*\right)\left(\A_\bfF\right)$ as follows:
\begin{itemize}
    \item at a place $u\notin \{v_1,v_2,w_2\}$ such that both the group $G\left(\bfW^*_u\right)$ and the local A-parameter $\Psi^\flat_u$ are unramified, it follows from \cite[Prop. 6.4]{MR2599005} \cite[Prop. 4.6.3(i)]{li2024arthur} that there is a unique unramified representation in the local A-packet $\Pi_{\Psi^\flat_u}\left(G\left(\bfW^*_u\right)\right)$, and we take $\Pi^\flat_u$ to be this unramified representation; according to \cite[Thm. 1.5.1(a)]{MR3135650} \cite[Prop. 4.6.3(i)]{li2024arthur}, $\Pi^\flat_u$ corresponds to the trivial character of $\calS_{\Psi^\flat_u}$; 
    
    \vskip 5pt

    \item at a place $u\notin \{v_1,v_2,w_2\}$ such that $G\left(\bfW^*_u\right)$ or $\Psi^\flat_u$ is not unramified, we take $\Pi^\flat_u$ to be an arbitrarily chosen representation in this A-packet; 

    \vskip 5pt

    \item at the places $v_1$ and $v_2$, we take $\Pi^\flat_{v_1}\in\Pi_{\Psi^\flat_{v_1}}\left(G\left(\bfW^*_{v_1}\right)\right)$ and $\Pi^\flat_{v_2}\in \Pi_{\Psi^\flat_{v_2}}\left(G\left(\bfW^*_{v_2}\right)\right)$ such that they correspond to each other under the canonical identification
    \[
        \Pi_{\Psi^\flat_{v_1}}\left(G\left(\bfW^*_{v_1}\right)\right)\simeq\Pi_{\Psi^\flat_{v_2}}\left(G\left(\bfW^*_{v_2}\right)\right);
    \]
    in particular, since the localization maps $\iota_{v_1}:\calS_{\Psi^\flat}\ra\calS_{\Psi^\flat_{v_1}}$ and $\iota_{v_2}:\calS_{\Psi^\flat}\ra\calS_{\Psi^\flat_{v_2}}$ agree, the characters $\eta^\flat_{v_1}$ and $\eta^\flat_{v_2}$ corresponding to $\Pi^\flat_{v_1}$ and $\Pi^\flat_{v_2}$ pull back to the same character of the global component group, i.e. $\iota^*_{v_1}\left(\eta^\flat_{v_1}\right)\cdot\iota^*_{v_2}\left(\eta^\flat_{v_2}\right)$ is trivial;

\vskip 5pt

    \item at the place $w_2$, by \cite[Thm. 6.1]{MR3679701} \cite[Lem. 7.3.3]{li2024arthur} the map
    \[
        J_{w_2}:\Pi_{\Psi^\flat_{w_2}}\left(G\left(\bfW^*_{w_2}\right)\right)\lra \Irr\left(\calS_{\Psi^\flat_{w_2}}\right)
    \]
    is a bijection; we take $\Psi^\flat_{w_2}\in\Pi_{\Psi^\flat_{w_2}}\left(G\left(\bfW^*_{w_2}\right)\right)$ to be the unique irreducible representation corresponding to the character $\eta^\flat_{w_2}$ of $\calS_{\Psi^\flat_{w_2}}$, where $\eta^\flat_{w_2}$ is determined by the formula
    \[
        \prod_u\iota^*_u\left(\eta^\flat_u\right)=\epsilon_{\Psi^\flat}.
    \]
    In this formula, $\iota_u: \calS_{\Psi^\flat}\ra\calS_{\Psi^\flat_u}$ is the localization map of component groups, $\eta^\flat_u$ is the character of $\calS_{\Psi^\flat_u}$ associated to $\Pi^\flat_u$, and $\epsilon_{\Psi^\flat}$ is the canonical sign character associated to the A-parameter $\Psi^\flat$. 
\end{itemize}
\vskip 5pt
Then, applying Arthur's multiplicity formula \cite[Thm. 1.5.2]{MR3135650} \cite[Thm. 1.3]{li2024arthur} to $G\left(\bfW^*\right)$, we know that $\Pi^\flat$ is an irreducible discrete automorphic representation of $G\left(\bfW^*\right)$. Moreover, it follows from \cite[Thm. 5.4.1]{AGIKMS2024LIR} \cite[Lem. 7.3.3]{li2024arthur} that $\Pi^\flat_{w_1}$ is the Aubert--Zelevinsky dual of a discrete series representation.

\vskip 5pt

$\diamond$ \textit{Step 2:} Now we let $\bfV$ be a maximally split $\epsilon$-symmetric space defined over $\bfF$ such that $\bfV_{v_1}\simeq \bfV_{v_2}\simeq V_{gp}$. Then $H\left(\bfV\right)$ is either a symplectic group or a globally split odd orthogonal group; in either case Arthur's multiplicity formula is available by \cite[Thm. 1.5.2]{MR3135650}. Fix a non-trivial additive character $\Psi_\bfF$ such that $\Psi_{\bfF,v}$ is in the $\left(F^\times\right)^2$-orbit of $\psi_F$. Consider the abstract theta lifting between $G\left(\bfW^*\right)$ and $H\left(\bfV\right)$. Let
\[
    \Sigma^\flat\coloneqq \theta^{\abs}_{\mathbf{V},\mathbf{W}^*,\Psi_{\bfF}}\left(\Pi^\flat\right).
\]
Then J-S. Li's inequality (Theorem \ref{T:J-S.LiInequality}) gives
\[
    m_{\disc}\left(\Pi^\flat\right) \leq m_{\disc}\left(\Sigma^\flat\right).
\]
Since $\Pi^\flat$ is a discrete automorphic representation of $G\left(\bfW^*\right)$, this inequality implies that $\Sigma^\flat$ is a discrete automorphic representation of $H\left(\bfV\right)$. We note that:

\begin{itemize}
    \item if $u$ is a finite place of $\bfF$ such that $G\left(\bfW^*_u\right)$, $H\left(\bfV_u\right)$, and the local A-parameter $\Psi^\flat_u$ are all unramified, then by \cite{MR658543} $\Sigma^\flat_u = \theta_{\bfW^*_u,\bfV_u\Psi_{\bfF,u}}\left(\Pi^\flat_u\right)$ is also unramified, with the L-parameter given by
    \[
        \phi_{\Psi^\flat_u}\chi_{\bfV_u}^{-1}\chi_{\bfW^*_u} + \left(\bigoplus_{j=\frac{\ell+1}{2}}^{-\frac{\ell+1}{2}}|\cdot|^j\right)\chi_{\bfW^*_u},
    \]
    where $\phi_{\Psi^\flat_u}$ is the L-parameter associated to $\Psi^\flat_u$; in particular, the elliptic A-parameter attached to $\Sigma^\flat$ is
    \[
        \Psi\coloneqq \Psi^\flat\chi_{\bfV}^{-1}\chi_{\bfW^*} + \chi_{\bfW^*}\boxtimes S_{-\ell};
    \]

    \vskip 5pt

    \item at the places $v_1$ and $v_2$ of $\bfF$, the localizations of the elliptic A-parameter attached to $\Sigma^\flat$ are $\Psi_{v_1}\simeq\Psi_{v_2}\simeq\psi$; moreover, the localization maps $\iota_{v_1}:\calS_{\Psi}\ra\calS_{\Psi_{v_1}}$ and $\iota_{v_2}:\calS_{\Psi}\ra\calS_{\Psi_{v_2}}$ agree. Note that by \cite{MR2767522} (see also \cite[Thm. 8.12]{MR3679701}), $\Pi_{\Psi_{v_1}}\left(H\left(\bfV_{v_1}\right)\right)\simeq \Pi_{\Psi_{v_2}}\left(H\left(\bfV_{v_2}\right)\right)$ are multiplicity free. Hence the characters $\eta'_{v_1}$ and $\eta'_{v_2}$ corresponding to $\Sigma^\flat_{v_1}$ and $\Sigma^\flat_{v_2}$ pull back to the same character of the global component group, i.e. $\iota^*_{v_1}\left(\eta'_{v_1}\right)\cdot\iota^*_{v_2}\left(\eta'_{v_2}\right)$ is trivial.
\end{itemize}

\vskip 5pt

$\diamond$ \textit{Step 3:} Finally we globalize the representation $\sigma_{gp}$ by modifying the auxiliary discrete automorphic representation $\Sigma^\flat$. We define an irreducible representation $\Sigma = \otimes_u \Sigma_u$ as follows:
\begin{itemize}
    \item at a place $u\notin \{v_1,v_2\}$, we take $\Sigma_u=\Sigma^\flat_u$; 

\vskip 5pt

    \item at the places $v_1$ and $v_2$, set $\Sigma_{v_1} = \Sigma_{v_2} = \sigma_{gp}$.
\end{itemize}
\vskip 5pt
Since the localization maps $\iota_{v_1}:\calS_{\Psi}\ra\calS_{\Psi_{v_1}}$ and $\iota_{v_2}:\calS_{\Psi}\ra\calS_{\Psi_{v_2}}$ agree and $\Pi_{\Psi_{v_1}}\left(H\left(\bfV_{v_1}\right)\right)\simeq \Pi_{\Psi_{v_2}}\left(H\left(\bfV_{v_2}\right)\right)$ are multiplicity free, the characters $\eta_{v_1}$ and $\eta_{v_2}$ corresponding to $\Sigma_{v_1}$ and $\Sigma_{v_2}$ pull back to the same character of the global component group, i.e. $\iota^*_{v_1}\left(\eta_{v_1}\right)\cdot\iota^*_{v_2}\left(\eta_{v_2}\right)$ is trivial. It follows from our construction that $\Sigma$ is an irreducible representation in the global A-packet $\Pi_\Psi\left(H\left(\bfV\right)\right)$ corresponding to the same character of $\calS_\Psi$ as $\Sigma^\flat$. Then, applying Arthur's multiplicity formula \cite[Thm. 1.5.2]{MR3135650} to $H\left(\bfV\right)$, we know that $\Sigma$ is an irreducible discrete automorphic representation of $H\left(\bfV\right)$. This completes the step of globalization.

\vskip 5pt

Using this discrete automorphic representation $\Sigma$, we can now finish the proof of Theorem \ref{T:Main-1} in the metaplectic and even orthogonal cases. We claim that $\Sigma$ is a low rank representation of rank $\dim W_{gp}$. To see this, note that $\Sigma^\flat$ is of rank $\dim W_{gp}$, since at each unramified place $u$, the localization
\[
    \Sigma^\flat_u \coloneqq \theta_{\bfW^*_u,\bfV_u,\Psi_{\bfF,u}}\left(\Pi^\flat_u\right)
\]
is of rank $\dim W_{gp}$. As $\Sigma$ and $\Sigma^\flat$ are in the same near equivalence class, $\Sigma$ is also of rank $\dim W_{gp}$.
Then, \cite[Prop. 5.7]{MR1448215} asserts that there exists a $\left(-\epsilon\right)$-symmetric space $\bfW$ over $\bfF$, together with an irreducible representation $\Pi=\otimes_u\Pi_u$ of $G\left(\bfW\right)\left(\A_\bfF\right)$, and an automorphic character $\dot\chi$ of $H\left(\bfV\right)\left(\A_{\bfF}\right)$, such that
\begin{equation*}
    \Sigma\simeq\theta^{\abs}_{\mathbf{V},\mathbf{W},\Psi_{\bfF}}\left(\Pi\right)\otimes\dot\chi.
\end{equation*}
By the uniqueness of $\Pi$ and $\dot\chi$, we see that at all unramified places $u$, $\Pi_u\simeq\Pi^\flat_u$ and $\dot\chi_u$ is trivial. Therefore the automorphic character $\dot\chi$ is trivial. It then follows from the conservation relation \cite{MR3369906} that $\bfW_{v_1}\simeq W_{gp}$ and
\[
    \Pi_{v_1}\simeq \pi_{gp}.
\]
Moreover, J-S. Li's inequality (Theorem \ref{T:J-S.LiInequality}) gives
\[
    m_{\disc}\left(\Sigma\right) = m_{\disc}\left(\theta^{\abs}_{\mathbf{V},\mathbf{W},\Psi_{\bfF}}\left(\Pi\right)\right) \leq m\left(\Pi\right),
\]
which implies that $\Pi$ occurs as an irreducible subrepresentation of $\calA\left(G\left(\bfW\right)\right)$. However, note that at the auxiliary place $w_1$, again by the conservation relation \cite{MR3369906} one has $\bfW_{w_1}\simeq \bfW^*_{w_1}$ and
\[
    \Pi_{w_1}\simeq \Pi^\flat_{w_1}\in\Pi_{\Psi^\flat_{w_1}}\left(G\left(\bfW^*_{w_1}\right)\right)
\]
is the Aubert--Zelevinsky dual of a discrete series representation. Therefore by the square integrable criterion \cite[Lem. I.4.11]{MR1361168}, we have
\[
    m_{\disc}\left(\Pi\right) = m\left(\Pi\right),
\]
i.e. any realization $\calV\subset\calA\left(G\left(\bfW\right)\right)$ of $\Pi$ must lie in the space of square integrable forms $\calA^2\left(G\left(\bfW\right)\right)$ (see also \cite[Prop. 7.5]{ChenZouAMF2024} for a similar argument), and thus gives the desired globalization of $\pi_{gp}$.

\vskip 5pt

As a direct consequence, we have:

\begin{Cor}\label{C:MetaNEvenOrthoGPUnitArthur}
Let $G\left(W\right)$ be a metaplectic group or quasi-split even orthogonal group over $F$, and $\pi$ an irreducible representation of $G\left(W\right)$. If $\pi$ is unitary, then its good parity part $\pi_{gp}$ is of Arthur type.    
\end{Cor}

\vskip 5pt

\begin{proof}
By Theorem \ref{T:Main-1}, one can globalize $\pi_{gp}$ to an irreducible discrete automorphic representation $\Pi$ of a global metaplectic group or an even orthogonal group $G\left(\bfW\right)$. Also note that in the case that $G$ is an even orthogonal group, our construction guaranties that $G\left(\bfW\right)\simeq G\left(\bfW^*\right)$ is globally quasi-split. Hence by Arthur's multiplicity formula \cite[Thm. 1.5.2]{MR3135650} \cite[Thm. 1.3]{li2024arthur} $\pi$ must be of Arthur type.

\end{proof}


\vskip 5pt

\subsection{Non-quasi-split odd orthogonal case}

Next we consider the case that $G=G\left(W\right)$ is a non-quasi-split odd orthogonal group. So by our construction, $H\left(V\right)$ is now a metaplectic group, and Arthur's multiplicity formula is available \cite{MR3866889} \cite{li2024arthur}. Moreover, the explicit construction of A-packets for metaplectic groups has recently been established in the work of J. Chen \cite{chen2026construction}. Therefore, the arguments from the previous subsection apply verbatim to prove Theorem \ref{T:Main-1} in non-quasi-split odd orthogonal case, with Corollary \ref{C:MetaNEvenOrthoGPUnitArthur} in place of Theorem \ref{T:Atobe-Minguez-1}. We shall omit the details for brevity.


\vskip 10pt

\section{Irreducibility of certain parabolic induction}\label{S:ThmMain-2NProof}

In this section, we extend a recent result of Bo\v{s}njak--Stadler \cite[Thm.~1.2]{bovsnjak2025irreducibility} to  those classical groups considered in Theorem \ref{T:Main-1} via stable range theta lifting. This irreducibility result will be used as an input in the proof of Theorem \ref{T:Main-3UnitarityRamanujanBound}, which extends \cite[Thm.~4.1]{atobe2025unitary}. Throughout this section, let $F$ be a non-Archimedean local field of characteristic zero.

\begin{Thm}\label{T:Main-2_IrrParaInd}
Let $u_1, \cdots, u_r$ be essentially Speh representations of $\GL_{d_1}\left(F\right),\cdots, \GL_{d_r}\left(F\right)$ and let $\pi$ be an irreducible, good parity discrete automorphic type representation of $G$, where $G$ is either 
\begin{itemize}
    \item a metaplectic group; or

    \vskip 5pt

    \item an even orthogonal group (not necessarily quasi-split); or

    \vskip 5pt

    \item a non-quasi-split odd orthogonal group 
\end{itemize}
defined over $F$. Then the parabolically induced representation $u_1\times\cdots\times u_r\rtimes \pi$ is irreducible if and only if
\[
\begin{cases}
    u_i\times u_j\\[5pt]
    u_i\times u_j^\vee\\[5pt]
    u_i\rtimes\pi
\end{cases}
\quad \textit{are irreducible for } 1\leq i\neq j \leq r.
\]
\end{Thm}

\vskip 5pt

Here, by an ``essentially Speh representation'', we mean a representation of the form $u_\rho\left(a,b\right)|\cdot|^x$, where $u_\rho\left(a,b\right)$ is a Speh representation as defined in \cite[Eq. 2.1]{bovsnjak2025irreducibility}, and $x\in\R$. The same theorem for symplectic groups and split special odd orthogonal groups has been established in \cite[Thm. 1.2]{bovsnjak2025irreducibility}.

\vskip 5pt

Note that the ``only if'' part of the theorem simply follows from induction in stages, as explicated at the beginning of \cite[Sect. 4.1]{bovsnjak2025irreducibility}. Therefore we shall focus on the ``if'' part; namely, when the conditions stated in the theorem hold, the parabolic induction is irreducible. We write
\[
    u_i\simeq u_{\rho_i}\left(a_i,b_i\right)|\cdot|^{x_i},
\]
where $\rho_i\in\calC_{\unit}\left(\GL_{k_i}\left(F\right)\right)$, $a_i,b_i\in\Z_{>0}$, and $x_i\in\R$. Similar to the proof of Theorem \ref{T:Main-1}, we pick a pair of spaces $W$ and $V$ as in Section \ref{sub:classical_groups_and_their_representations}, such that:

\begin{itemize}
    \item the group $G$ is isomorphic to the group $G\left(W\right)$ defined in Section \ref{sub:classical_groups_and_their_representations};

    \vskip 5pt

    \item the space $V$ is maximally split, and the dimension of $V$ is ``\textit{large enough}''.
\end{itemize}
\vskip 5pt
Precisely, ``{large enough}'' here means the following two requirements: 
\begin{enumerate}
    \item the Witt index $r_V$ satisfies $r_V>\dim W + \sum_ik_ia_ib_i$;

    \vskip 5pt

    \item $\ell\neq -3$, and for any $\rho\in\bigcup_i\left(\scusp\left(u_i\right)\cup\scusp\left(u_i^\vee\right)\right)\cup\scusp\left(\pi\right)\backslash\left\{\pi_{sc}\right\}$, if we write $\rho\simeq\rho_0|\cdot|^x$ for some $\rho_0\in\calC_{\unit}\left(\GL\right)$ and $x\in\R$, then $\frac{1-\ell}{2}>|x|$.
\end{enumerate}
\vskip 5pt
Here we recall that $\ell = \dim W -\dim V+\epsilon$ is negative. Put $\widetilde{W}_i\coloneqq W+\calH_{-\epsilon}^{k_ia_ib_i}$ (resp. $\widetilde{V}_i\coloneqq V+\calH_{\epsilon}^{k_ia_ib_i}$), where $\calH_{-\epsilon}$ (resp. $\calH_{\epsilon}$) is the split $2$-dimensional $-\epsilon$-symmetric space (resp. $\epsilon$-symmetric space), also known as the hyperbolic plane. We also set $\widetilde{W} \coloneqq W + \calH_{-\epsilon}^{\sum_ik_ia_ib_i}$ and $\widetilde{V} \coloneqq V + \calH_{\epsilon}^{\sum_ik_ia_ib_i}$. In particular, the ``large enough'' condition implies that the dual pairs $G\left(W\right)\times H\left(V\right)$, $G\left(\widetilde{W}_i\right)\times H\left(\widetilde{V}_i\right)$ and $G\left(\widetilde{W}\right)\times H\left(\widetilde{V}\right)$ are in the stable range. We fix a non-trivial additive character $\psi_F$, consider the theta liftings from $G\left(W\right)$ to $ H\left(V\right)$, from $G\left(\widetilde{W}_i\right)$ to $H\left(\widetilde{V}_i\right)$ and from $G\left(\widetilde{W}\right)$ to $H\left(\widetilde{V}\right)$. 

\vskip 5pt

\subsection{Metaplectic and even orthogonal case} 

Again, it would be convenient to first consider the case that $G=G\left(W\right)$ is a metaplectic group or an even orthogonal group. So $H\left(V\right)$ is either a split odd orthogonal group or a symplectic group. 

\begin{Lem}\label{L:ThmMain-2LengthPreserving}
In the context of the above, the length of the $H\left(\widetilde{V}\right)$-representation (resp. $H\left(\widetilde{V}_i\right)$-representation)
\[
    \Hom_{G\left(\widetilde{W}\right)}\left(\omega_{\widetilde{V},\widetilde{W},\psi_F},u_1\times\cdots\times u_r\rtimes \pi\right)_{sm} \quad \left(\textit{resp. } \Hom_{G\left(\widetilde{W}_i\right)}\left(\omega_{\widetilde{V}_i,\widetilde{W}_i,\psi_F},u_i\rtimes \pi\right)_{sm}\right)
\]
coincides with the length of the $G\left(\widetilde{W}\right)$-representation $u_1\times\cdots\times u_r\rtimes \pi$ (resp. $G\left(\widetilde{W}_i\right)$-representation $u_i\rtimes \pi$). Here the subscript ``$sm$'' means taking smooth vectors.
\end{Lem}

\vskip 5pt

\begin{proof}
In our previous work \cite[Def. 4.2]{MR4712829}, we defined a full subcategory $\calR^\dagger_{\widetilde{V}}\left(G\left(\widetilde{W}\right)\right)$ of the category $\calR\left(G\left(\widetilde{W}\right)\right)$ of finite length smooth representations of $G\left(\widetilde{W}\right)$. Consider the functor
\[
    \Hom_{G\left(\widetilde{W}\right)}\left(\omega_{\widetilde{V},\widetilde{W},\psi_F},-\right)_{sm}:\calR^\dagger_{\widetilde{V}}\left(G\left(\widetilde{W}\right)\right) \lra \calR\left(H\left(\widetilde{V}\right)\right),
\]
where $\calR\left(H\left(\widetilde{V}\right)\right)$ is the category of finite length smooth representations of $H\left(\widetilde{V}\right)$. This functor enjoys the following properties:

\begin{itemize}
    \item by \cite[Prop. 5.1]{MR4712829}, this functor is exact;

    \vskip 5pt

    \item since the dual pair $G\left(\widetilde{W}\right)\times H\left(\widetilde{V}\right)$ is in the stable range, for any irreducible representation $\widetilde{\pi}\in\calR^\dagger_{\widetilde{V}}\left(G\left(\widetilde{W}\right)\right)$, one has $\Hom_{G\left(\widetilde{W}\right)}\left(\omega_{\widetilde{V},\widetilde{W},\psi_F},\widetilde{\pi}\right)_{sm}\neq 0$; moreover, by \cite[Thm. 6.1]{MR4712829} $\Hom_{G\left(\widetilde{W}\right)}\left(\omega_{\widetilde{V},\widetilde{W},\psi_F},\widetilde{\pi}\right)_{sm}$ is irreducible.
\end{itemize}
\vskip 5pt
These properties imply that the functor $\Hom_{G\left(\widetilde{W}\right)}\left(\omega_{\widetilde{V},\widetilde{W},\psi_F},-\right)_{sm}$ preserves lengths. Note that by our ``large enough'' convention on $\dim V$, we have $u_1\times\cdots\times u_r\rtimes \pi\in \calR^\dagger_{\widetilde{V}}\left(G\left(\widetilde{W}\right)\right)$. Therefore the length of $\Hom_{G\left(\widetilde{W}\right)}\left(\omega_{\widetilde{V},\widetilde{W},\psi_F},u_1\times\cdots\times u_r\rtimes \pi\right)_{sm}$ coincides with the length of $u_1\times\cdots\times u_r\rtimes \pi$. The assertion for $u_i\rtimes \pi$ follows similarly.

\end{proof}

\vskip 5pt

By this lemma, to show that $u_1\times\cdots\times u_r\rtimes \pi$ is irreducible, we only need to show that $\Hom_{G\left(\widetilde{W}\right)}\left(\omega_{\widetilde{V},\widetilde{W},\psi_F},u_1\times\cdots\times u_r\rtimes \pi\right)_{sm}$ is irreducible. Similar to \cite[Prop. 5.2]{MR3714507}, by using Kudla's filtration and a cuspidal support argument, one can show that there is an isomorphism
\[
    \Hom\left(\omega_{\widetilde{V},\widetilde{W},\psi_F},u_1\times\cdots\times u_r\rtimes \pi\right)_{sm}
\simeq  u_1\chi_V^{-1}\chi_W\times\cdots\times u_r\chi_V^{-1}\chi_W\rtimes \Hom_{G\left({W}\right)}\left(\omega_{{V},{W},\psi_F},\pi\right)_{sm}.
\]
On the right hand side, each $u_i\chi_V^{-1}\chi_W\simeq u_{\rho_i\chi_V^{-1}\chi_W}\left(a_i,b_i\right)|\cdot|^{x_i}$ is an essentially Speh representation. Moreover, the irreducible representation
\[
\Hom_{G\left({W}\right)}\left(\omega_{{V},{W},\psi_F},\pi\right)_{sm}\simeq \theta_{V,W,\psi_F}\left(\pi\right)^\vee
\]
is of Arthur type. To see this, we globalize $\pi$ to an irreducible discrete automorphic representation $\Pi$ of a global classical group $G\left({\bfW}\right)$, and consider its abstract theta lift $\theta^{\abs}_{\bfV,\bfW,\Psi_\bfF}\left(\Pi\right)$ to a globally quasi-split classical group $H\left({\bfV}\right)$ (which globalizing $H\left({V}\right)$). By J-S. Li's inequality (Theorem \ref{T:J-S.LiInequality}), $\theta^{\abs}_{\bfV,\bfW,\Psi_\bfF}\left(\Pi\right)$ is an irreducible discrete automorphic representation; then by Arthur's multiplicity formula \cite[Thm. 1.5.2]{MR3135650}, as a localization of $\theta^{\abs}_{\bfV,\bfW,\Psi_\bfF}\left(\Pi\right)$, the representation $\theta_{V,W,\psi_F}\left(\pi\right)$ is of Arthur type, and so is its contragredient.

\vskip 5pt

Therefore we are in a situation to apply \cite[Thm. 1.2]{bovsnjak2025irreducibility}. It only remains to check
\[
    \begin{cases}
    u_i\chi_V^{-1}\chi_W\times u_j\chi_V^{-1}\chi_W\\[5pt]
    u_i\chi_V^{-1}\chi_W\times \left(u_j\chi_V^{-1}\chi_W\right)^\vee\\[5pt]
    u_i\chi_V^{-1}\chi_W\rtimes\Hom_{G\left({W}\right)}\left(\omega_{{V},{W},\psi_F},\pi\right)_{sm}
\end{cases}
\quad \textit{are irreducible for } 1\leq i\neq j \leq r.
\]
Note that $u_i\chi_V^{-1}\chi_W\times u_j\chi_V^{-1}\chi_W\simeq \left(u_i\times u_j\right)\chi_V^{-1}\chi_W$, and since $\chi_V,\chi_W$ are quadratic, one has $u_i\chi_V^{-1}\chi_W\times \left(u_j\chi_V^{-1}\chi_W\right)^\vee\simeq \left(u_i\times u_j^\vee\right)\chi_V^{-1}\chi_W$. These representations are all irreducible. To show the irreducibility of $u_i\chi_V^{-1}\chi_W\rtimes\Hom_{G\left({W}\right)}\left(\omega_{{V},{W},\psi_F},\pi\right)_{sm}$, again we appeal to Kudla's filtration (as in \cite[Prop. 5.2]{MR3714507}); one has an isomorphism
\[
    u_i\chi_V^{-1}\chi_W\rtimes\Hom_{G\left({W}\right)}\left(\omega_{{V},{W},\psi_F},\pi\right)_{sm} \simeq \Hom_{G\left(\widetilde{W}_i\right)}\left(\omega_{\widetilde{V}_i,\widetilde{W}_i,\psi_F},u_i\rtimes \pi\right)_{sm}.
\]
By the above lemma, the length of $\Hom_{G\left(\widetilde{W}_i\right)}\left(\omega_{\widetilde{V}_i,\widetilde{W}_i,\psi_F},u_i\rtimes \pi\right)_{sm}$ coincides with the length of $u_i\rtimes \pi$. Since $u_i\rtimes \pi$ is irreducible, so is $u_i\chi_V^{-1}\chi_W\rtimes\Hom_{G\left({W}\right)}\left(\omega_{{V},{W},\psi_F},\pi\right)_{sm}$.
This completes the proof in the metaplectic and even orthogonal case.

\vskip 5pt

\vskip 5pt

\subsection{Non-quasi-split odd orthogonal case}

Next we consider the case that $G=G\left(W\right)$ is a non-quasi-split odd orthogonal group. So by our construction, $H\left(V\right)$ is now a metaplectic group, and now Theorem \ref{T:Main-2_IrrParaInd} is available for $H\left(V\right)$. Therefore, the arguments from the previous subsection apply verbatim to prove Theorem \ref{T:Main-2_IrrParaInd} in the non-quasi-split odd orthogonal case, with the metaplectic case of Theorem \ref{T:Main-2_IrrParaInd} in place of \cite[Thm. 1.2]{bovsnjak2025irreducibility}. We shall omit the details for brevity.

\vskip 10pt

\section{A slightly beyond case}\label{sec:beyond_case}

Due to the lack of proof of the Ramanujan conjecture, in many global questions one needs to consider representations that are not necessarily of Arthur type. Thanks to the weak Ramanujan bound, in the setting of classical groups, for global purposes it would be sufficient to consider representations of the form
\begin{equation}\label{E:ParaIndRamanujanBound}
    \widetilde{\pi} \coloneqq u_{\rho_1}\left(a_1,b_1\right)|\cdot|^{x_1}\times\cdots\times u_{\rho_r}\left(a_r,b_r\right)|\cdot|^{x_r}\rtimes \pi,
\end{equation}
where for each $1\leq i\leq r$, $\rho_i\in\calC_{\unit}\left(\GL_{k_i}\left(F\right)\right)$, $x_i$ is a real number such that $0\leq x_i<\frac{1}{2}$, and $\pi$ is an irreducible good parity Arthur type or discrete automorphic type representation of a classical group. Suppose this induced representation is irreducible. In \cite[Thm. 4.1]{atobe2025unitary}, Atobe and M\'inguez determined precisely when it is unitary. In this section, we extend \cite[Thm. 4.1]{atobe2025unitary} to those groups considered in Theorem \ref{T:Main-1}. Let $F$ be a non-Archimedean local field of characteristic zero.

\begin{Thm}\label{T:Main-3UnitarityRamanujanBound}
Let $G$ be either 
\begin{itemize}
    \item a metaplectic group; or

    \vskip 5pt

    \item an even orthogonal group (not necessarily quasi-split); or

    \vskip 5pt

    \item a non-quasi-split odd orthogonal group, 
\end{itemize}
defined over $F$, and $\pi$ is an irreducible good parity discrete automorphic type representation of $G$. Suppose that the parabolically induced representation $\widetilde{\pi}$ in (\ref{E:ParaIndRamanujanBound}) is irreducible. For each $\rho\in\calC_{\unit}\left(\GL\right)$ and each pair of positive integers $\left(a,b\right)$, we set
\[
    I\left(\rho,a,b\right) = \left\{1\leq i\leq r\,\big|\,\rho_i\simeq \rho,\, a_i=a,\,b_i=b\right\}
\]
Then $\widetilde{\pi}$ is unitary if and only if for each $\rho$ and $\left(a,b\right)$, the following conditions hold:
\begin{itemize}
    \item if $\rho\not\simeq \rho^\vee$, then
    \[
        \left\{x_i\,\big|\,i\in I\left(\rho,a,b\right),\, x_i\neq 0\right\} = \left\{x_i\,\big|\,i\in I\left(\rho^\vee,a,b\right),\, x_i\neq 0\right\};
    \]
    \vskip 5pt

    \item if $\rho\simeq\rho^\vee$ and $\left|I\left(\rho,a,b\right)\right|$ is odd, then the unitary induction $u_\rho\left(a,b\right)\rtimes \pi$ is irreducible.
\end{itemize}
\end{Thm}

\vskip 5pt

\subsection{Proof of the ``if'' part}

First of all, we follow the argument in \cite[Sect. 4.2]{atobe2025unitary} to prove the ``if'' part of Theorem \ref{T:Main-3UnitarityRamanujanBound}, namely, we show that if $\widetilde{\pi}$ satisfies the conditions in Theorem \ref{T:Main-3UnitarityRamanujanBound}, then it is unitary.

\vskip 5pt

The proof is by induction on the non-negative integer $r$. The base case $r=0$ holds trivially. Suppose now the theorem holds for all $r'<r$. We proceed by a case-by-case analysis.

\vskip 5pt

$\diamond$ \textit{Case 1:} There exists some $1\leq i\leq r$, such that $x_i=0$. Then the representation 
\[
    \widetilde{\pi}' \coloneqq \bigtimes^r_{k=1,\,k\neq i} u_{\rho_k}\left(a_k,b_k\right)|\cdot|^{x_k}\rtimes \pi
\]
is unitary by the induction hypothesis. In this case
\[
    \widetilde{\pi} \simeq u_{\rho_i}\left(a_i,b_i\right) \rtimes \widetilde{\pi}'
\]
is also unitary, since it is a normalized parabolic induction from a unitary representation on a Levi subgroup.

\vskip 5pt

$\diamond$ \textit{Case 2:} For all $1\leq i\leq r$, we have $x_i\neq 0$; and there exists a pair of indices $1\leq i\neq j\leq r$ such that $\rho_i\simeq \rho_j^\vee$, $a_i=a_j$, $b_i=b_j$, and $x_i=x_j$. In this case, consider
\[
    \widetilde{\pi}' \coloneqq \bigtimes^r_{k=1,\,k\notin \{i,j\}} u_{\rho_k}\left(a_k,b_k\right)|\cdot|^{x_k}\rtimes \pi.
\]
This parabolically induced representation is unitary by the induction hypothesis. Then
\begin{align*}
    \widetilde{\pi} \simeq \left(u_{\rho_i}\left(a_i,b_i\right)|\cdot|^{x_i}\times u_{\rho_i}\left(a_i,b_i\right)|\cdot|^{-x_i}\right)\rtimes \widetilde{\pi}'
\end{align*}
is a normalized parabolic induction from a unitary representation on a Levi subgroup, hence is also unitary.

\vskip 5pt

$\diamond$ \textit{Case 3:} For all $1\leq i\leq r$, we have $x_i\neq 0$ and $\rho_i\simeq \rho_i^\vee$; and there exists a pair of indices $1\leq i\neq j\leq r$ such that $\rho_i\simeq \rho_j$, $a_i=a_j$, $b_i=b_j$, and $x_i>x_j$. In this case, consider
\[
    \widetilde{\pi}_s \coloneqq \left(u_{\rho_i}\left(a_i,b_i\right)|\cdot|^{s}\times u_{\rho_j}\left(a_j,b_j\right)|\cdot|^{x_j}\right)\rtimes \left(\bigtimes^r_{k=1,\,k\notin \{i,j\}} u_{\rho_k}\left(a_k,b_k\right)|\cdot|^{x_k}\rtimes \pi\right).
\]
Since $\rho_i$ is self-dual and unitary, we see that $\widetilde{\pi}_s$ is irreducible and Hermitian for $x_j\leq s\leq x_i$. By the same argument as in the previous case, $\widetilde{\pi}_{x_j}$ is irreducible and unitary. Then it follows from a standard deformation argument (see \cite[Prop. 2.3(3)]{atobe2025unitary}) that $\widetilde{\pi}\simeq\widetilde{\pi}_{x_i}$ is unitary.

\vskip 5pt

$\diamond$ \textit{Case 4:} For all $1\leq i\leq r$, we have $x_i\neq 0$, $\rho_i\simeq \rho_i^\vee$, and that $I\left(\rho,a,b\right)$ is a singleton or empty for each $\rho$ and pair of integers $\left(a,b\right)$. In this case, for parameters $\left(s_1,\cdots,s_r\right)$ with $0\leq s_i\leq x_i$, we consider
\[
    \widetilde{\pi}\left(s_1,\cdots,s_r\right) \coloneqq u_{\rho_1}\left(a_1,b_1\right)|\cdot|^{s_1}\times\cdots\times u_{\rho_r}\left(a_r,b_r\right)|\cdot|^{s_r}\rtimes \pi.
\]
Combining the assumption and Theorem \ref{T:Main-2_IrrParaInd}, we see that $\widetilde{\pi}\left(0,\cdots,0\right)$ is irreducible and unitary. Since each $\rho_i$ is self-dual and unitary, the representation $\widetilde{\pi}\left(s_1,\cdots,s_r\right)$ is irreducible and Hermitian for any $\left(s_1,\cdots,s_r\right)$ with $0\leq s_i\leq x_i$. Again by the standard deformation argument \cite[Prop. 2.3(3)]{atobe2025unitary}, we know that $\widetilde{\pi}\simeq \widetilde{\pi}\left(x_1,\cdots,x_r\right)$ is unitary.

\vskip 5pt

This completes the proof of the ``if'' part of Theorem \ref{T:Main-3UnitarityRamanujanBound}.

\vskip 5pt

\subsection{Proof of the ``only if'' part: metaplectic and even orthogonal case}

Next we prove the ``only if'' part of Theorem \ref{T:Main-3UnitarityRamanujanBound}. As in the proofs of Theorem \ref{T:Main-1} and Theorem \ref{T:Main-2_IrrParaInd}, the main tool is the stable range theta lifting. We shall employ the same setting as in Section \ref{S:ThmMain-2NProof}. As before, it would be convenient to deal with metaplectic and even orthogonal case first, and then deal with the non-quasi-split odd orthogonal case.

\vskip 5pt

So now we let $G = G\left(W\right)$ be a metaplectic group or an even orthogonal group, and we shall consider the theta lifting between $G\left(\widetilde{W}\right)$ and a sufficiently large split odd orthogonal group or symplectic group $H\left(\widetilde{V}\right)$, for which the same theorem \cite[Thm. 4.1]{atobe2025unitary} has already been established. Suppose the irreducible parabolically induced representation $\widetilde{\pi}$ in (\ref{E:ParaIndRamanujanBound}) is unitary, our goal is to show the conditions in Theorem \ref{T:Main-3UnitarityRamanujanBound} hold. We consider
\[
    \Theta_{\widetilde{V},\widetilde{W},\psi_F}\left(\widetilde{\pi}\right)^\vee \simeq \Hom_{G\left(\widetilde{W}\right)}\left(\omega_{\widetilde{V},\widetilde{W},\psi_F},\widetilde{\pi}\right)_{sm}\quad
    \left(\textit{resp. } \Theta_{{V},{W},\psi_F}\left({\pi}\right)^\vee \simeq \Hom_{G\left({W}\right)}\left(\omega_{{V},{W},\psi_F},{\pi}\right)_{sm}\right).
\]
Then, similar to \cite[Prop. 5.2]{MR3714507}, by using Kudla's filtration and a cuspidal support argument, one can show that there is an isomorphism
\begin{equation}\label{E:AuxParaIndThetaStableRange}
    \Hom_{G\left(\widetilde{W}\right)}\left(\omega_{\widetilde{V},\widetilde{W},\psi_F},\widetilde{\pi}\right)_{sm}
\simeq  
\end{equation}
\[
u_{\rho_1\chi_V^{-1}\chi_W}\left(a_1,b_1\right)|\cdot|^{x_1}\times\cdots\times u_{\rho_r\chi_V^{-1}\chi_W}\left(a_r,b_r\right)|\cdot|^{x_r}\rtimes \Hom_{G\left({W}\right)}\left(\omega_{{V},{W},\psi_F},\pi\right)_{sm}.
\]
Moreover: 
\begin{itemize}
    \item by \cite{MR1001840} and \cite[Cor. 7.3]{MR4712829}, $\Theta_{\widetilde{V},\widetilde{W},\psi_F}\left(\widetilde{\pi}\right)$ (resp. $\Theta_{{V},{W},\psi_F}\left({\pi}\right)$) is irreducible and unitary, hence so is its contragredient $\Theta_{\widetilde{V},\widetilde{W},\psi_F}\left(\widetilde{\pi}\right)^\vee$ (resp. $\Theta_{{V},{W},\psi_F}\left({\pi}\right)^\vee$);

    \vskip 5pt

\item as $\pi$ is of discrete automorphic type, by J-S. Li's inequality (Theorem \ref{T:J-S.LiInequality}), $\Theta_{{V},{W},\psi_F}\left({\pi}\right)$ is also of discrete automorphic type; then by Arthur's multiplicity formula \cite[Thm. 1.5.2]{MR3135650}, it is of Arthur type, and so is its contragredient $\Theta_{{V},{W},\psi_F}\left({\pi}\right)^\vee$.
\end{itemize}
\vskip 5pt
Therefore we can apply \cite[Thm. 4.1]{atobe2025unitary} to the parabolically induced representation in (\ref{E:AuxParaIndThetaStableRange}). To distinguish notations, we shall use $I_W\left(\rho,a,b\right)$ and $I_V\left(\rho,a,b\right)$ to denote those sets attached to $\widetilde{\pi}$ and $\Theta_{\widetilde{V},\widetilde{W},\psi_F}\left(\widetilde{\pi}\right)$ in Theorem \ref{T:Main-3UnitarityRamanujanBound} and \cite[Thm. 4.1]{atobe2025unitary}. One has
\[
    I_W\left(\rho,a,b\right) = I_V\left(\rho\chi_V^{-1}\chi_W,a,b\right).
\]
It follows that:
\begin{itemize}
    \item if $\rho\not\simeq \rho^\vee$, then $\rho\chi_V^{-1}\chi_W \not\simeq \left(\rho\chi_V^{-1}\chi_W\right)^\vee$; by \cite[Thm. 4.1]{atobe2025unitary}, one has
    \[
        \left\{x_i\,\big|\,i\in I_V\left(\rho\chi_V^{-1}\chi_W,a,b\right),\, x_i\neq 0\right\} = \left\{x_i\,\big|\,i\in I_V\left(\rho^\vee\chi_V^{-1}\chi_W,a,b\right),\, x_i\neq 0\right\},
    \]
    and this implies that
    \[
        \left\{x_i\,\big|\,i\in I_W\left(\rho,a,b\right),\, x_i\neq 0\right\} = \left\{x_i\,\big|\,i\in I_W\left(\rho^\vee,a,b\right),\, x_i\neq 0\right\};
    \]
    \vskip 5pt

    \item if $\rho\simeq \rho^\vee$ and $\left|I_W\left(\rho,a,b\right)\right|$ is odd, then $\rho\chi_V^{-1}\chi_W \simeq \left(\rho\chi_V^{-1}\chi_W\right)^\vee$ and $\left|I_V\left(\rho\chi_V^{-1}\chi_W,a,b\right)\right|$ is odd; by \cite[Thm. 4.1]{atobe2025unitary}, the unitary induction
    \[
        u_{\rho\chi_V^{-1}\chi_W}\left(a,b\right)\rtimes \Hom_{G\left({W}\right)}\left(\omega_{{V},{W},\psi_F},\pi\right)_{sm}
    \]
    is irreducible; similar to the proof of Lemma \ref{L:ThmMain-2LengthPreserving}, the length of the unitary induction
    \[
        u_{\rho}\left(a,b\right)\rtimes\pi
    \]
    is the same as the length of $u_{\rho\chi_V^{-1}\chi_W}\left(a,b\right)\rtimes \Hom_{G\left({W}\right)}\left(\omega_{{V},{W},\psi_F},\pi\right)_{sm}$, hence it is irreducible.
\end{itemize}
\vskip 5pt
In conclusion, the conditions in Theorem \ref{T:Main-3UnitarityRamanujanBound} hold. This completes the proof of metaplectic and even orthogonal case.

\vskip 5pt

\subsection{Proof of the ``only if'' part: non-quasi-split odd orthogonal case}

Next we consider the case that $G=G\left(W\right)$ is a non-quasi-split odd orthogonal group. So by our construction, $H\left(V\right)$ is now a metaplectic group, and now Theorem \ref{T:Main-3UnitarityRamanujanBound} is available for $H\left(V\right)$. Therefore, the arguments from the previous subsection apply verbatim to prove Theorem \ref{T:Main-3UnitarityRamanujanBound} in the non-quasi-split odd orthogonal case, with the metaplectic case of Theorem \ref{T:Main-3UnitarityRamanujanBound} in place of \cite[Thm. 4.1]{atobe2025unitary}. We shall omit the details for brevity.

\vskip 10pt

\section{Remarks on low rank unitary representations}
\label{sec:low_rank}

Finally, we would like to remark on an application of \cite[Thm. 3.1]{atobe2025unitary} (and Theorem \ref{T:Main-1}) to low rank unitary representations, which could be regarded as a converse of a result of J-S. Li \cite{MR1001840}.

\vskip 5pt

Let $F$ be a non-Archimedean local field of characteristic zero, and $G\left(W\right)$ a classical group considered in \cite[Thm. 3.1]{atobe2025unitary} and Theorem \ref{T:Main-1}. Suppose that
\begin{equation*}
    \pi \coloneqq u_{\rho_1}\left(a_1,b_1\right)|\cdot|^{x_1}\times\cdots\times u_{\rho_r}\left(a_r,b_r\right)|\cdot|^{x_r}\rtimes \pi_0
\end{equation*}
is an irreducible unitary representation of $G\left(W\right)$. Here, we allow $r=0$; in the case that $r\neq 0$, for each $1\leq i\leq r$, $\rho_i\in\calC_{\unit}\left(\GL_{k_i}\left(F\right)\right)$, $x_i$ is a real number such that $0\leq x_i<\frac{1}{2}$; and $\pi_0$ is an irreducible good parity unitary representation of a smaller classical group (of the same type as $G\left(W\right)$). Suppose further that:
\begin{itemize}
    \item there is another classical group $H\left(V^\flat\right)$, such that $H\left(V^\flat\right)\times G\left(W\right)$ forms a reductive dual pair, and $r_W>\dim V^\flat$; in particular,  $H\left(V^\flat\right)\times G\left(W\right)$ is in the stable range;

    \vskip 5pt

    \item there is an irreducible representation $\sigma^\flat$ of $H\left(V^\flat\right)$, such that $\pi\simeq \theta_{W,V^\flat,\psi_F}\left(\sigma^\flat\right)$.
\end{itemize}
\vskip 5pt
Then one can ask: is $\sigma^\flat$ unitary? We have the following answer:

\begin{Cor}
In the above setting, suppose that the exponents in the supercuspidal support of $\sigma^\flat$ satisfy the following bound: 
for any $\rho\in\scusp\left(\sigma^\flat\right)\backslash\left\{\sigma^\flat_{sc}\right\}$, if we write $\rho\simeq\rho_0|\cdot|^x$ for some $\rho_0\in\calC_{\unit}\left(\GL\right)$ and $x\in\R$, then
\[
|x|\leq \begin{cases}
    \frac{\dim V^\flat+1}{2} \quad & \textit{if $H\left(V^\flat\right)$ is symplectic};\\[5pt]
    \frac{\dim V^\flat-1}{2} \quad & \textit{if $H\left(V^\flat\right)$ is orthogonal};\\[5pt]
    \frac{\dim V^\flat}{2} \quad & \textit{if $H\left(V^\flat\right)$ is metaplectic}.
\end{cases}
\]
Then $\sigma^\flat$ is unitary. Consequently, $\pi$ is a low rank unitary representation.
\end{Cor}
\begin{Rmk}
The above bound is motivated by the supercuspidal support of the trivial representation. More precisely, it is exactly the largest exponent in the supercuspidal support of the trivial representation of the quasi-split pure inner form. 
\end{Rmk}
\vskip 5pt

\begin{proof}
By \cite[Thm. 4.1]{atobe2025unitary} and Theorem \ref{T:Main-3UnitarityRamanujanBound}, together with an argument similar to \cite[Prop. 5.2]{MR3714507}, it suffices to consider the case $r=0$, i.e. $\pi=\pi_0$. Note that by \cite[Thm. 3.1]{atobe2025unitary} and Theorem \ref{T:Main-1}, $\pi$ is of Arthur type or discrete automorphic type. When $G\left(W\right)$ is quasi-split, we can make use of A-packets. If $\psi$ is a local A-parameter of $G\left(W\right)$ such that $\pi\in\Pi_\psi\left(G\left(W\right)\right)$, then by Lemma \ref{L:LargeSL2Type} $\psi$ must contain a large $\SL_2$-type. The same globalization argument as in Section \ref{sub:metaplectic_and_even_orthogonal_case} then yields a globalization of $\sigma^\flat$ to an irreducible discrete automorphic representation, and consequently $\sigma^\flat$ must be unitary.

\vskip 5pt

When $G\left(W\right)$ is non-quasi-split, we consider another huge quasi-split classical group $H\left(V^\sharp\right)$, such that $G\left(W\right)\times H\left(V^\sharp\right)$ forms a reductive dual pair, $\chi_{V^\sharp}=\chi_{V^\flat}$ and $r_{V^\sharp}>\dim W$. Let $\psi^\sharp$ be a local A-parameter of $H\left(V^\sharp\right)$ such that $\theta_{V^\sharp,W,\psi_F}\left(\pi\right)\in\Pi_{\psi^\sharp}\left(H\left(V^\sharp\right)\right)$. Then similar to Lemma \ref{L:LargeSL2Type}, one can show that
\[
    \chi_W\boxtimes S_{-\ell^\flat} + \chi_W\boxtimes S_{-\ell^\sharp} \subset \psi^\sharp,
\]
where $\ell^\flat$ (resp. $\ell^\sharp$) is the integer associated to the dual pair $H\left(V^\flat\right)\times G\left(W\right)$ (resp. $G\left(W\right)\times H\left(V^\sharp\right)$) as in Section \ref{sub:classical_groups_and_their_representations}. Then we can use the same globalization argument as in Section \ref{sub:metaplectic_and_even_orthogonal_case}. The representation $\theta_{V^\sharp,W,\psi_F}\left(\pi\right)$ can be suitably globalized to an irreducible discrete representation $\Sigma^\sharp$, which has the global elliptic A-parameter $\Psi^\sharp$ such that
\[
    \chi_\bfW\boxtimes S_{-\ell^\flat} + \chi_\bfW\boxtimes S_{-\ell^\sharp} \subset \Psi^\sharp.
\]
As in Section \ref{sub:metaplectic_and_even_orthogonal_case}, the Jordan block $\chi_\bfW\boxtimes S_{-\ell^\sharp}$ suggests that $\Sigma^\sharp$ can descend to an irreducible discrete automorphic representation $\Pi$ (which globalizes $\pi$), and the Jordan block $\chi_\bfW\boxtimes S_{-\ell^\flat}$ suggests that $\Pi$ can further descend to an irreducible discrete automorphic representation $\Sigma^\flat$ (which globalizes $\sigma^\flat$). This implies that $\sigma^\flat$ is of discrete automorphic type, hence unitary.

\end{proof}

\vskip 15pt

\bibliographystyle{alpha}
\bibliography{UnitaryDualClassicalRef}

\end{document}